\documentclass[reqno]{amsart}
\usepackage[textwidth=5.125in,textheight=598pt]{geometry}
\usepackage{amssymb,mathtools,enumitem,xurl}
\usepackage[hidelinks]{hyperref}
\hypersetup{pdfauthor={Feizheng Huang, Zhaobo Liu, Peng Zhang, Yuesheng Zhuo},pdftitle={Global controllability of the Navier--Stokes equations with a scalar control}}
\numberwithin{equation}{section}
\newtheorem{theorem}{Theorem}[section]
\newtheorem{lemma}[theorem]{Lemma}
\newtheorem{corollary}[theorem]{Corollary}
\newtheorem{proposition}[theorem]{Proposition}
\theoremstyle{remark}
\newtheorem{remark}[theorem]{Remark}
\allowdisplaybreaks[2]

\newcommand{\eps}{\varepsilon}
\newcommand{\avg}[1]{\langle #1\rangle}
\newcommand{\R}{\mathbb R}
\newcommand{\N}{\mathcal N}
\newcommand{\Tr}{\operatorname{Tr}}

\newcommand{\E}{\mathcal E}
\newcommand{\Lop}{\mathcal L}
\newcommand{\ii}{\mathrm i}
\newcommand{\supp}{\operatorname{supp}}
\newcommand{\tanp}{\mathrm{tan}}
\newcommand{\Div}{\operatorname{div}}
\newcommand{\TT}{\mathcal T}

\begin{document}
\title[Scalar control of the Navier--Stokes equations]{Global controllability of the Navier--Stokes equations with a scalar control}
\author[F. Huang]{Feizheng Huang}
\author[Z. Liu]{Zhaobo Liu}
\author[P. Zhang]{Peng Zhang}
\author[Y. Zhuo]{Yuesheng Zhuo}
\thanks{Zhaobo Liu is the corresponding author. All four authors are with the Institute for Advanced Study, Shenzhen University, Shenzhen, China. Emails are \href{mailto:1755064921@qq.com}{\mbox{\texttt{1755064921@qq.com}}} (F.~Huang), \href{mailto:liuzhaobo@szu.edu.cn}{\mbox{\texttt{liuzhaobo@szu.edu.cn}}} (Z.~Liu), \href{mailto:xt201zp@163.com}{\mbox{\texttt{xt201zp@163.com}}} (P.~Zhang), and \href{mailto:yorzenn@gmail.com}{\mbox{\texttt{yorzenn@gmail.com}}} (Y.~Zhuo)}

\begin{abstract}
We study the small-time global exact controllability of the incompressible
Navier--Stokes equations in a bounded smooth domain under a scalar control
acting along a prescribed direction. In dimension three, for every smooth field
of lines on an open part of the boundary, any initial velocity in the energy
space can be steered in arbitrarily short time to match any free Leray--Hopf
trajectory; when the line field is tangent on an open subset, initial data in
$H^1_0$ and smooth free targets admit a strong controlled solution throughout.
In dimensions two and three, we also give new proofs of exact matching and
approximate controllability for a scalar interior force and for a normal
boundary velocity. Quadratic convection generates the missing components.
For tangential controls, a cubic interaction of boundary harmonics
produces an effective normal flux. The zeroth and first depth moments of the
resulting stress separate wall shear from the tangential gradient of the adjoint pressure.
\end{abstract}
\maketitle

\section{Introduction}
J.-L.~Lions \cite{Lions91,Lions97} asked whether localized controls suffice for
exact controllability of the incompressible Navier--Stokes equations.
Suppose that the direction of the boundary velocity is prescribed at each
point of the control region. Can one still steer the fluid to any free
trajectory in arbitrarily short time? In three dimensions the answer is yes
for every smooth, time-independent line field.

\subsection{Boundary control along a prescribed line field}
Let $D\subset\R^d$, $d=2,3$, be a bounded connected open set with $C^\infty$
boundary $S$, and let $n$ and $N=-n$ denote the outward and inward unit normals
on $S$. Fix $\nu>0$ and $T>0$. We consider the Navier--Stokes
system
\begin{equation}\label{NSall}
\left\{
\begin{aligned}
 &u_t-\nu\Delta u+(u\cdot\nabla)u+\nabla p=F &&\text{in }(0,T)\times D,\\
 &\Div u=0 &&\text{in }(0,T)\times D,\\
 &u=g &&\text{on }(0,T)\times S,\\
 &u(0,\cdot)=u_* &&\text{in }D.
\end{aligned}
\right.
\end{equation}
Here $F$ is a distributed force and $g$ a boundary velocity. For boundary
control $F=0$ and $g$ vanishes off a nonempty relatively open set
$\Gamma\subset S$, with $\int_S g(t,\cdot)\cdot n\,dS=0$ for almost every $t$.
We require neither connectedness of $S$ nor regularity of $\partial\Gamma$.

Let $\Tr$ denote the trace. Write $(u,v)=\int_D u\cdot v\,dx$ (with full
contraction for matrices), $\|u\|_2=(u,u)^{1/2}$, and set
\[
\begin{aligned}
 H&=\{v\in L^2(D)^d:\Div v=0,\ v\cdot n=0\},\qquad
 V=H\cap H^1_0(D)^d,\quad \|v\|_V=\|\nabla v\|_2,\\
 V_\Gamma&=\{v\in H^1(D)^d:\Div v=0,\ \Tr v=0\text{ on }S\setminus\Gamma\},\qquad
 H_\Gamma=\overline{V_\Gamma}^{\,L^2(D)^d},
\end{aligned}
\]
where $v\cdot n=0$ in $H$ is understood weakly and $\langle\cdot,\cdot\rangle$
denotes the $V'$--$V$ pairing. Write $C_w$ for weak continuity and, on an interval $I$,
$\E(I)=H^1(I;L^2(D)^d)\cap L^2(I;H^2(D)^d)\subset C(\overline I;H^1(D)^d)$.
Strong solutions have $u\in\E(I)$ and $\nabla p\in L^2(I\times D)^d$. For
$g=0$, a \emph{Leray--Hopf solution} \cite{Leray,Hopf} is a distributional
solution in $C_w([0,T];H)\cap L^2(0,T;V)$ attaining $u_*$ strongly in
$L^2(D)^d$ and satisfying
\[
 \frac12\|u(t)\|_2^2+\nu\int_s^t\|\nabla u\|_2^2\,dr
 \le \frac12\|u(s)\|_2^2+\int_s^t(F,u)\,dr
\]
for $s=0$ and almost every $s\in(0,T)$, in each case for all $t\in[s,T]$. A \emph{free trajectory}
is a Leray--Hopf solution with $F=0$ and arbitrary initial datum in $H$.
A \emph{weak boundary trajectory}
from $u_*\in H_\Gamma$ solves \eqref{NSall} in distributions, belongs to
$C_w([0,T];H_\Gamma)\cap L^2(0,T;V_\Gamma)$, has trace $g$ and tends to $u_*$
strongly in $L^2$ at $0$.
For $0<\tau<T$, we say $u$ \emph{matches} $\bar u$ by time $\tau$ if $u=\bar u$ on $[\tau,T]$.

For $d=3$ let $L$ be a smooth, time-independent field of lines through
the origin in $\R^3$ on $\Gamma$. We require almost everywhere
\begin{equation}\label{line}
 g(t,y)\in L(y)\quad (y\in\Gamma),\qquad
 g=0\ \text{on }S\setminus\Gamma,\qquad
 \int_S g(t,y)\cdot n(y)\,dS(y)=0 .
\end{equation}
An \emph{energy solution} of \eqref{NSall}--\eqref{line} is a weak boundary
trajectory admitting a solenoidal lifting
$B\in C([0,T];L^2(D)^3)\cap L^2(0,T;H^1(D)^3)$ of $g$, vanishing near $0$ and
$T$, with $\partial_t B\in L^2(0,T;V')$, such that
$w=u-B\in C_w([0,T];H)\cap L^2(0,T;V)$ satisfies
\begin{align}
 \frac12\|w(t)\|_2^2+\nu\int_s^t\|\nabla w\|_2^2\,dr
 &\le \frac12\|w(s)\|_2^2\notag\\
 &\quad -\int_s^t\big(\langle B_t,w\rangle+\nu(\nabla B,\nabla w)
                  +((u\cdot\nabla)B,w)\big)\,dr
 \label{energy}
\end{align}
for $s=0$ and almost every $s\in(0,T)$, in each case for all $t\in[s,T]$.
When fluid crosses the boundary, $u$ may leave $H$.

The line field may be tangent at some points and transverse at others.
\begin{theorem}\label{main}
Let $d=3$ and let $L$ be a smooth line field on $\Gamma$. For every $T>0$,
every $0<\tau<T$, every $u_*\in H$, and every free trajectory $\bar u$ on $[0,T]$,
there exists an energy solution $u$ of \eqref{NSall}--\eqref{line} that matches $\bar u$
by time $\tau$.

One may take $g=qa$ on a patch $\Gamma_0\Subset\Gamma$, where $a$ is a smooth
unit vector field spanning $L$ and $\supp q\Subset(0,\tau)\times\Gamma_0$.
With $g$ and $q$ extended by zero, we have
$q\in L^2(\R;H^{1/2}(S))\cap H^{1/4}(\R;L^2(S))$.

If $u_*\in V$ and $\bar u$ is smooth, one can choose $u$ so that
\eqref{energy} holds with equality and
$u\in C([0,T];L^2(D)^3)\cap L^4((0,T)\times D)^3$.
\end{theorem}

On a tangent patch we obtain a strong solution and a more regular trace.
\begin{theorem}\label{tangent}
In Theorem~\ref{main}, if $L$ is tangent to $S$ on a nonempty open subset of
$\Gamma$, then for $u_*\in V$ and a smooth free trajectory $\bar u$ the
solution can be chosen strong on $[0,T]$, with scalar control
$q\in C([0,T];H^{1/2}(S))\cap L^2(0,T;H^{3/2}(S))\cap H^{3/4}(0,T;L^2(S))$
that is smooth except possibly at a single time.
\end{theorem}

\begin{remark}
Theorem~\ref{main} covers every constant direction on a flat patch, though the
control cost may depend on the angle to $S$. For transverse $L$, the
corrections in Section~\ref{iterate} have summable energy, while their traces
may fail to lie in $L^2(0,T;H^1(S))$. For $u_*\in V$ and smooth free targets,
strong solvability for arbitrary $L$ remains open.
\end{remark}

\begin{corollary}\label{joining}
In Theorem~\ref{main}, given two free trajectories $u^-,u^+$ on $[0,T]$ and
$0\le a<b\le T$, there exists an energy solution agreeing with $u^-$ on $[0,a]$
and with $u^+$ on $[b,T]$, with control supported compactly in
$(a,b)\times\Gamma$.
\end{corollary}

\subsection{Scalar interior force and normal boundary velocity}
Liao, L\"u, Wang, and Zhang \cite{LLWZ} established the following remarkable results.
We give alternative proofs.
For interior control take $g=0$ in \eqref{NSall} and $F=ef$ supported in a nonempty
open set $\omega\subset D$. We prescribe the direction $e$ of the force before
applying the Helmholtz projection.

\begin{theorem}\leavevmode\phantomsection\label{interior}%
Let $d=2,3$, $T>0$, $u_*\in H$, and let $e\in\R^d$ be a prescribed unit vector.
\begin{enumerate}[label=\textup{(\roman*)}]
\item For every $0<\tau<T$ and every free trajectory $\bar u$, there exists
$f\in C_c^\infty((0,\tau)\times\omega)$ for which a Leray--Hopf solution of
\eqref{NSall} with $g=0$ and $F=ef$ matches $\bar u$ by time $\tau$.
\item For every $y\in H$ and $\eta>0$, there exist $f\in C_c^\infty((0,T)\times\omega)$
and a corresponding Leray--Hopf solution $u$ with $\|u(T)-y\|_2<\eta$.
For $y\in V$ one may require $\|u(T)-y\|_{H^1(D)^d}<\eta$.
\end{enumerate}
In \textup{(ii)} and in \textup{(i)} for $\bar u=0$, given $0<t_0<T$ one may
choose a solution strong on $[t_0,T]$, or on $[0,T]$ if $u_*\in V$.
\end{theorem}

On $S$ write $w_{\tanp}=w-(w\cdot n)n$ and set
$V_{\Gamma,n}=\{v\in V_\Gamma:(\Tr v)_{\tanp}=0\}$.

\begin{theorem}\label{normal}
Let $d=2,3$, $T>0$, let $u_*\in H_\Gamma$, and impose $g=qn$ on $(0,T)\times S$.
\begin{enumerate}[label=\textup{(\roman*)}]
\item For every $0<\tau<T$ and every free trajectory $\bar u$, there is a weak boundary trajectory
$u$ from $u_*$ matching $\bar u$ by time $\tau$. For $u_*\in H$ and any
nonempty relatively open $\Gamma_0\subset\Gamma$ one may take
$q\in C_c^\infty((0,\tau)\times\Gamma_0)$. If $u_*\in V$, the solution may be
chosen strong on $[0,b]$ and equal to $\bar u$ on $[b,T]$ for some $b<\tau$,
and strong on $[0,T]$ if $\bar u=0$.
\item For every $y\in H_\Gamma$ and $\eta>0$, there is a weak boundary trajectory
$u$ from $u_*$ strongly continuous in $L^2(D)^d$ at $T$ with $\|u(T)-y\|_2<\eta$.
If $y\in V_{\Gamma,n}$, one may require $u(T)-y\in V$ and
$\|u(T)-y\|_{H^1(D)^d}<\eta$.
\end{enumerate}
\end{theorem}

\begin{remark}\label{rem:intnorm}
In Theorem~\ref{interior}, given two free trajectories $u^-,u^+$ and $0\le a<b\le T$,
one may follow $u^-$ up to $t_1$ and $u^+$ from $t_2$ for some $a<t_1<t_2<b$, with a
strong transition on $[t_1,t_2]$ and force supported compactly in $(t_1,t_2)\times\omega$.
In Theorem~\ref{normal}\textup{(ii)}, $u(T)-y\in V$ prescribes the full terminal trace.
With all components of $g$ available this holds for every $y\in V_\Gamma$.
In the plane the approximating trajectories are continuous in $L^2(D)^2$,
as are the matching trajectories until they coincide with their targets.
\end{remark}

We now allow oblique controls or nonzero boundary values for the target.
\begin{corollary}\label{oblique}
In Theorem~\ref{normal}\textup{(i)}, let $u_*\in H$ and suppose a fixed unit
vector $e\in\R^d$ satisfies $|e\cdot n(y_0)|>1/\sqrt2$ at some
$y_0\in\Gamma_0$. Then the same matching and strong solution assertions hold
with $g=ef$, $f\in C_c^\infty((0,\tau)\times\Gamma_0)$, and
$\int_{\Gamma_0} f(t,y)e\cdot n(y)\,dS(y)=0$ for all $t\in(0,T)$.
\end{corollary}

\begin{corollary}\label{rough}
Let $d=2,3$, $0<\tau<T$, let $u_*\in H_\Gamma$, and let $\bar u$ be a weak boundary
trajectory with $\bar u\in L^\infty((a,b)\times D)^d$ and
$\partial_t\bar u\in L^2((a,b)\times D)^d$ for some $0<a<b<\tau$. With all
boundary components available on $\Gamma$, a weak boundary trajectory from
$u_*$ can match $\bar u$ by time $\tau$. If $\bar u$ is smooth on
$[a,b]\times\overline D$ and its trace is normal on $(a,T)$, a purely normal
control suffices.
\end{corollary}

\subsection{Previous results and linear obstructions}
Coron and Fursikov \cite{CF} proved global exact controllability on a closed
surface. With no-slip walls, Carleman estimates gave local exact matching by
distributed controls \cite{Ima,FCfull}, later reduced to $d-1$ components
\cite{FGIP,CG}. A single component, even on all of $D$, need not give
approximate controllability of the Stokes system \cite{CL}. In three dimensions
Coron and Lissy \cite{CL} achieved local null controllability by the return
method and algebraic inversion. Finitely many fixed spatial profiles lead to
a different problem \cite{AS,NR}.

Fursikov \cite{Fur} studied boundary null controllability in three dimensions.
For Navier slip, Coron \cite{Coron96} proved approximate controllability in two
dimensions and Guerrero \cite{Gue} proved local exact matching. With friction,
Coron, Marbach, and Sueur \cite{CMS} proved global exact controllability and
Liao, Sueur, and Zhang \cite{LSZ} obtained smooth controls. For no-slip walls,
Coron, Marbach, Sueur, and Zhang \cite{CMSZ} treated a rectangle with a small
distributed force. Huang, Liu, and Zhuo \cite{HLZ} proved global exact joining
on smooth domains by interior vector forces or unrestricted boundary velocities.

Our proofs of the results of \cite{LLWZ} in Theorems~\ref{interior} and~\ref{normal}
and Corollaries~\ref{oblique} and~\ref{rough} use \cite{HLZ} for comparison and density
and \cite{FC} for rough targets.

\subsection{Main ideas of the proof and plan of the paper}
On a smooth interval we first approach the target, then correct the error on
successively shorter intervals. Superlinear decay offsets the exponential cost.
Section~\ref{base} constructs comparison trajectories and obtains a symmetric stress
from a Carleman estimate for the adjoint symmetric gradient. In Section~\ref{smallinterior}
interior waves reproduce the stress modulo scalar multiples of the identity, while Stokes waves
supply the missing tangential velocity for normal and oblique controls.

For Theorems~\ref{main} and~\ref{tangent}, Section~\ref{reduction} gives endpoint approximation and
Section~\ref{iterate} corrects the error with four pulses per node. Transverse controls
act on pressure through the normal trace and on shear through convection.
For tangential controls, surface integration by parts yields the tangential pressure gradient.
The adjoint equation relates it to the second normal derivative of the adjoint velocity.
The zeroth and first depth moments of stress pair with shear and this derivative, respectively. Two harmonics
generate both moments by cubic interaction, and two scales separate them.

\section{Comparison trajectories and common estimates}\label{base}
We take $\nu=1$ since $u(t)=\nu v(\nu t)$ scales force and pressure by $\nu^2$
and boundary velocity by $\nu$. The positive constants $c,C$ may vary from line to line.
We write $A\lesssim B$ for $A\le CB$. Subscripts indicate parameter dependence. On short intervals
the $\E(I)$ norm includes $\|\cdot\|_{C(\overline I;H^1)}$. Write
$Du=(\partial_j u_i)_{1\le i,j\le d}$, $A\mathbin{:}B=\sum_{i,j}A_{ij}B_{ij}$,
$\avg{\cdot}$ for period averages, and $(\Div T)_i=\sum_j\partial_j T_{ij}$
for row divergence. On $S$, let $(f,g)_S=\int_S f\cdot g\,dS$,
$\partial_N=-\partial_n$, $\partial_{NN}=\partial_r^2|_{r=0}$ in inward normal
coordinates, and $\nabla_S,\Div_S$ be the surface gradient and divergence.
For a Banach space $X$ we write $C^k_t X$, $L^p_t X$, $H^k_t X$ for
$C^k(\overline I;X)$, $L^p(I;X)$, $H^k(I;X)$, often omitting $t$ and component counts.
Velocities are solenoidal and momentum equations hold modulo gradients.
For solenoidal $Y$, smooth unless otherwise stated, set $\N=\N_0$ and
\[
 \Lop_Y v=v_t-\Delta v+\Div(Y\otimes v+v\otimes Y),\qquad
 \N_Y(v)=\Lop_{Y+v/2}v .
\]

\subsection{Stokes estimates and stability}
Let $P$ be the Helmholtz projection on $L^p$, $1<p<\infty$. The Stokes operator
$A=-P\Delta$ on $H$ with domain $H^2(D)^d\cap V$ extends to $A:V\to V'$
by $\langle Au,v\rangle=(\nabla u,\nabla v)$. For $Q\in L^2$ and $v\in V$,
$\langle P\Div Q,v\rangle=-(Q,Dv)$. We use the solenoidal lift of
\cite[Chapter IV]{Galdi}. On $I=[a,a+l]$, $0<l\le1$, take $u\in C L^3$ and $v\in\E(I)$.
Allowing $\|u\|_{C L^4}=+\infty$, we have by \cite[Appendix A.1]{HLZ}
\begin{equation}\label{eq:product}
 \|u\cdot\nabla v\|_{L^2_{t,x}}\le
 C\min\{\|u\|_{C L^3},l^{1/8}\|u\|_{C L^4}\}\|v\|_{\E(I)},
\end{equation}
so transport can be absorbed, also in the adjoint, for small $\|u\|_{C L^3}$
or for bounded $\|u\|_{C L^4}$ and small $l$. For $U$
bounded in $\E(I)$, contraction solves $P\N(U+w)=0$ with $\Tr w=0$ and
\begin{equation}\label{strong}
 \|w\|_{\E(I)}\le C\big(\|w(a)\|_V+\|P\N(U)\|_{L^2_{t,x}}\big),
\end{equation}
provided the right-hand side is small. With a fixed lift, an $L^\infty_t L^4_x$ bound
suffices for continuation. For $w\in\E(I)$ of zero trace, apply
the linear estimate to $(t-a)w$ with source $w$. By \eqref{eq:product}
we can absorb transport on short subintervals, uniformly for bounded
$\|U\|_\E$ and either bounded $\|w\|_{CL^4}$ or small $\|w\|_{CL^3}$. Thus
\begin{equation}\label{late}
 P\N_U(w)=0\quad\Longrightarrow\quad
 \|w\|_{\E([a+l/2,a+l])}\le Cl^{-1}\|w\|_{L^2(I\times D)} .
\end{equation}

For the Dirichlet Stokes semigroup $S_t=e^{-tA}$ put $\phi=S_tP\xi$,
$\|\xi\|_{4/3}\le1$. By analyticity and regularity \cite{Giga,Sohr,Galdi},
$\|\phi\|_{W^{j,4/3}}\lesssim t^{-j/2}$ for $j=0,1,2$, $0<t\le T$.
By interpolation on parallel slices at depth $r$ in a fixed collar, we obtain
\begin{equation}\label{eq:semigroup}
 \|\nabla\phi\|_2+\sup_r\|\nabla\phi(\cdot,r)\|_{4/3}
 \lesssim \|\phi\|_{W^{1,4/3}}^{1/4}\|\phi\|_{W^{2,4/3}}^{3/4}
 \lesssim t^{-7/8}.
\end{equation}
We also have $\|\phi\|_2\lesssim t^{-3/8}$. For
$z_t-\Delta z+\nabla p=F+\Div Q$, $\Div z=0$ with tangential trace
$\Tr z=f$, by duality against $\phi$ and Cauchy--Schwarz we have
\begin{equation}\label{mildcost}
 \begin{aligned}
 \|z\|_{C L^4}&\lesssim \|z(a)\|_4+
 \min\{\|F\|_{L^1 L^4},l^{1/8}\|F\|_{L^2_{t,x}}\}\\
 &\quad +l^{1/8}(\|Q\|_{L^\infty L^2}+\|f\|_{L^\infty L^4(S)}).
 \end{aligned}
\end{equation}
Green's formula yields $\mathcal K*f$ with $(\mathcal K(t)f,\xi)=(f,\partial_N S_tP\xi)_S$.
Cutting off short lags ensures continuity in $L^4(D)^d$, and eigenfunction tests
imply uniqueness. Absorbing the quadratic term on short intervals produces mild $C L^4$ solutions.

\subsection{Terminal duality and smoothing}
For $\xi\in V'$, integration by parts leads to the adjoint
$-\phi_t-\Delta\phi+\nabla\pi=EY$, $\Div\phi=0$, $\Tr\phi=0$, $\phi(t_1)=\xi$,
where $E=D\phi+(D\phi)^\top$. Testing $P\Lop_Y z=PF$ with zero initial and
boundary data against $\phi$, we obtain
\begin{equation}\label{i:dual}
 \int_0^{t_1}(F,\phi)\,dt=\langle\xi,z(t_1)\rangle,\qquad
 \|\phi\|_{L^2_{t,x}}\lesssim \|\xi\|_{V'} .
\end{equation}
Apply the linear estimate to $(t_1-t)^{j+1}\partial_t^j\phi$, starting with
source $\phi$. Induction controls commutators and weight derivatives, gaining
two spatial derivatives per step \cite[Appendix A.1]{HLZ}.
The forward case follows by lifting the boundary data.
For zero-mean pressure, removing the weights and embedding on $[0,t_1-r]$, we obtain
\begin{equation}\label{smooth}
 \|\phi\|_{C^{m+2}}+\|\pi\|_{C^{m+1}}\le C_m r^{-M_m}\|\xi\|_{V'} .
\end{equation}

Suppose $w\in L^2((0,h)\times D)^d$, $0<h\le1$, solves $P\N_Y(w)=0$ strongly
on $[3h/4,h]$ with zero trace, under either hypothesis preceding \eqref{late}. For
$P\Lop_Y z=P\Div(w^{\otimes2})$ with zero data, duality defines $z(h)$ with
\begin{equation}\label{terminalstress}
 \|z(h)\|_V\le Ch^{-M}\|w\|_{L^2((0,h)\times D)}^2 ,
\end{equation}
by \eqref{smooth} against the $L^1$ stress on $[0,7h/8]$ and
\eqref{late}, \eqref{eq:product} and linear regularity thereafter.
For fixed smooth drift, $C,C_m,M_m,M$ are independent of the interval length.

\subsection{Linear control by a symmetric stress}\label{commonlin}
\begin{lemma}\label{stresslemma}
For smooth solenoidal drift $Y$ on $[0,l]$ ($0<l\le1$), a ball $B\Subset D$,
and every $v_0\in H$, there exists a symmetric tensor $\Sigma$, smooth after
zero extension and supported in $[0,l]\times B$, such that the solution of
$P\Lop_Y U=-P\Div\Sigma$, $U(0)=v_0$, $\Tr U=0$ satisfies
\begin{equation}\label{eq:stresscost}
 U(l)=0,\qquad \|\Sigma\|_{C^j}\le C_j e^{C_j/l^4}\|v_0\|_2 .
\end{equation}
\end{lemma}

\begin{proof}
\textit{Step 1.} For $\phi(l)\in H$, let $(\phi,\pi)$ solve the backward adjoint
at $t_1=l$ and set $z=\Div E=\Delta\phi$. Applying $\Delta-\nabla\Div$
eliminates $\nabla\pi$ and yields
\[
 \Delta E=Dz+(Dz)^\top,\qquad
 -z_t-\Delta z=Y\cdot\nabla z+\sum_j[\Delta-\nabla\Div,Y_j]E_{\cdot j},
\]
since the $j$-th column satisfies $\Div E_{\cdot j}=z_j$ and hence
$(\Delta-\nabla\Div)E_{\cdot j}=\partial_j z$.

\textit{Step 2.} Fix nested balls $B''\Subset B'\Subset B$. Translate
$(l/3,2l/3)$ to $(0,L)$ with $L=l/3$ and take $\eta$ as in \cite[equation 2.1]{CG}, positive in
$D$, zero on $S$, critical only in $B''$. Fix $k$ and then $s$ large, and set
\[
 \rho=s\left(\frac L{t(L-t)}\right)^4,\quad
 b=e^{2k\max\eta}-1,\quad M=e^{-\rho(5b+1-e^{k\eta})}.
\]
We apply \cite[Lemma 2.6]{BP} to $e^{-4b\rho}\Psi$, where $\Psi=(E,z)$.
We keep the coefficient of the time derivative equal to $1$ for $z$ and let it
tend to zero for $E$ by uniformity. With weight parameter $k$, $(m,r)=(4,0)$,
$sL^4\ge Ce^{Ck}(L^4+L^8)$, and $M_*=\min_S M=e^{-5b\rho}$,
\begin{equation}\label{strain:scalar}
\begin{aligned}
 J&=\int M^2(\rho^3|\Psi|^2+\rho|\nabla\Psi|^2)\\
 &\lesssim\int_{B''\times(0,L)}e^{-8b\rho}\rho^3|\Psi|^2
 +\int_{S\times(0,L)}M_*^2\rho|\partial_n\Psi|^2 .
\end{aligned}
\end{equation}
For fixed $k$,
$1+|\rho'|^2\lesssim\rho^{5/2}$ allows absorption of the terms from time
differentiation and the first-order commutators.

\textit{Step 3.} For integers $r\ge0$ set $w_r=M_*\rho^{3/2-5r/4}$.
We claim that
\begin{equation}\label{strain:reg}
 \|w_r\partial_t^i\phi\|_{L^2 H^{2(r+1-i)}}\le C_r\sqrt J
 \qquad (0\le i\le r+1).
\end{equation}
For $r=0$, $J$ controls $w_0\Delta\phi$, so Dirichlet regularity and the projected
equation suffice. For $r\ge1$ apply parabolic Stokes regularity to
$w_r\partial_t^r\phi$. The induction hypothesis bounds the terms where a derivative
acts on $Y$ or the weight, since $|w_r'|+w_r\le C_rw_{r-1}$. We then descend
from $i=r$ to $i=0$, gaining two spatial derivatives at each step by stationary Stokes regularity.
By H\"older's inequality, the boundary term in \eqref{strain:scalar} is at most
$C\sup\rho^{-1/8}J$ since
\[
 \|\partial_n\Psi\|_{L^2(S)}^2
 \lesssim \|\phi\|_{H^3}\|\phi\|_{H^4}
 \lesssim \|\phi\|_{H^2}^{1/2}\|\phi\|_{H^4}^{3/2},
 \qquad M_*^2\rho^{9/8}=w_0^{1/2}w_1^{3/2}.
\]
Take $\chi\in C_c^\infty(B')$ with $\chi=1$ on $B''$ and set
$w=\chi e^{-3b\rho}\rho^{5/2}$. Integrating by parts,
\[
 \int\chi^2e^{-8b\rho}\rho^3|z|^2
 =-\int e^{-8b\rho}\rho^3 E\mathbin{:}D(\chi^2z)
 \lesssim \|wE\|_{L^2_{t,x}}\sqrt J ,
\]
since one factor of $\chi$ remains when the derivative acts on $\chi$, leaving
weight $M_*\sqrt\rho$. Absorb the boundary and local $z$ terms.
In the original time variable, by backward energy and Korn's inequality we have
\begin{equation}\label{strain:obs}
 \|\phi(0)\|_2\le e^{C/l^4}\sqrt J,\qquad
 \sqrt J\lesssim \|wE\|_{L^2_{t,x}}\lesssim \|E\|_{L^2((l/3,2l/3)\times B')}.
\end{equation}

\textit{Step 4.} By \eqref{strain:obs}, $wE\mapsto-(v_0,\phi(0))$ has a Riesz representative
$\Theta$ in the $L^2$ closure of $\{wE:\phi(l)\in H\}$, of norm at most
$e^{C/l^4}\|v_0\|_2$. As $w^2/M_*$ decays exponentially, \eqref{strain:reg}
bounds every Sobolev norm of the zero extension of $w^2E$ by $C_j\|wE\|_{L^2_{t,x}}$.
Closure, embedding and duality establish \eqref{eq:stresscost} for $\Sigma=2w\Theta$ since
\[
 \|\Sigma\|_{C^j}\le C_j\|\Theta\|_{L^2_{t,x}}\le C_j e^{C/l^4}\|v_0\|_2,\qquad
 \int\Sigma\mathbin{:}D\phi=-(v_0,\phi(0)).
\]
\end{proof}

\subsection{An exterior control ball}\label{sec:base}
Enlarge $D$ across a graph patch $Q\Subset\Gamma$ to a smooth domain
$\widetilde D$ containing a ball $B_{\mathrm{ext}}\Subset\widetilde D\setminus\overline D$
\cite[Section 9.2]{HLZ}. Extend $Y$ by \cite{Seeley}. Subtracting the integral of
its divergence along the graph axis from the corresponding component yields a
smooth solenoidal extension $\widetilde Y$.

\begin{lemma}\label{lem:base}
For $h>0$, smooth solenoidal $Y$ on $[0,h]$ and $v_0\in V$, each equation
\textup{(i)} $P\N_Y(U)=0$, \textup{(ii)} $P\Lop_Y U=0$ admits a solenoidal
$U\in\E([0,h])$ with $U(0)=v_0$, smooth for $t>0$, zero near $h$, with
$\supp\Tr U\Subset(0,h)\times Q$. In \textup{(ii)} for $h\le1$ we can take
$U=0$ on $[h/2,h]$, with $\Tr U$ supported in $[h/16,h/2]$ and confined to a fixed
compact subset of $Q$. For a fixed patch we then have
\begin{equation}\label{eq:lin}
 \|U\|_\E+\|U\|_{C^j([h/32,h]\times\overline D)}
       +\|\Tr U\|_{C^j}\le C_j e^{C_j/h^4}\|v_0\|_V .
\end{equation}
\end{lemma}

\begin{proof}
Let $U_0$ solve $P\N_Y(U_0)=0$ (or $P\Lop_Y U_0=0$ in \textup{(ii)}) on $D$
from $v_0$ with zero trace, extended to $\widetilde U_0$ on $\widetilde D$ by
\cite{Seeley}. For small $l<h/2$, let $\beta$ decrease smoothly from $1$ to $0$
on $[l/4,l/2]$ (unit $L^1$ norm for $\beta'$), and solve on $\widetilde D$ from
zero with zero trace,
\[
 \Lop_{\widetilde Y}Z=-\beta'\widetilde U_0
 +\Div\big(\beta\widetilde U_0^{\otimes2}-(\beta\widetilde U_0+Z)^{\otimes2}\big),
 \qquad U=\beta U_0+Z|_D ,
\]
omitting the divergence term in \textup{(ii)}. Since $-\beta'\widetilde U_0$ is
bounded in $L^1L^4$, mild contraction \eqref{mildcost} and strong continuation
produce $Z$ on $[0,l]$. By \cite[Theorem 4]{HLZ} or Lemma~\ref{stresslemma},
a control in $B_{\mathrm{ext}}$ then drives $Z$ to zero in time $\min(h,1)/8$. In \textup{(ii)}
take $l=h/4$. The source vanishes near zero, so \eqref{smooth}, stationary
regularity and \eqref{eq:stresscost} imply \eqref{eq:lin}.
\end{proof}

Lemmas~\ref{stresslemma} and~\ref{lem:base} hold uniformly on subintervals of a
fixed smooth flow.

\section{Scalar interior force and normal boundary control}\label{smallinterior}
We use a common estimate to correct the error by interior or boundary waves.

\subsection{One-step correction and scalar interior control}\label{sec:interior}
Take $e=e_d$ by rotation and fix a ball $B\Subset\omega$. For smooth
solenoidal $Y$ on $[0,h]$, $0<h\le1$, the case $v_0=0$ is trivial.
For $0\ne v_0\in V$ and integer $m\ge2$ set
\begin{equation}\label{i:scale}
 x=\|v_0\|_V,\ q=18(m+1),\ \lambda=x^{1/q},\ K=K_m(h)=C_m e^{C_m/h^4}.
\end{equation}
Choose $C_m$ independently of $h$ and $v_0$ so that $K$ dominates the terminal stress, adjoint, Leibniz,
and amplitude bounds (and their products) through order $q+3$, and
assume $Kx^{1/3}$ is small.

\begin{lemma}\leavevmode\phantomsection\label{onecorrection}%
Let $v,W\in\E([0,h])$ be solenoidal with $v(0)=v_0$.
Assume $\|v\|_\E\le Kx^{1/3}$ and, modulo gradients,
\begin{equation}\label{step:diff}
 \Lop_Y(v-W)=-R-\Div(v^{\otimes2}),\qquad \Tr(v-W)=g .
\end{equation}
Write $R=\sum_j R_j e^{\ii jt/\lambda^2}$ for finitely many fixed nonzero
integers. Assume $W$, $g$, and $R_j$ have compact time support in $(0,3h/4)$
with
\begin{equation}\label{i:res}
 \|W\|_{L^2_{t,x}}\le K\sqrt x,\qquad
 \|g\|_{L^2_{t,S}}\le Kx,\qquad
 \|R_j\|_{H^q_t L^2_x}\le K\sqrt x/\lambda .
\end{equation}
For the backward adjoint $(\phi,\pi)$ of Section~\ref{base} with smooth
terminal datum $\xi\in V'$ of unit norm at $t_1=h$,
\begin{equation}\label{step:mean}
 \begin{aligned}
 \langle\xi,v(h)\rangle&=(v_0,\phi(0))
       +\int_0^h\int_S g\cdot(\partial_N\phi+\pi n)\,dS\,dt\\
 &\quad+\int_0^h\int_D W^{\otimes2}\mathbin{:}D\phi\,dx\,dt+O(K^5x\lambda).
 \end{aligned}
\end{equation}
\end{lemma}

\begin{proof}
For the adjoint with unit $L^2$ forcing and zero terminal data, $\partial_N\phi+\pi n$
and $\phi_t$ are uniformly bounded in $L^2_{t,S}$ and $L^2_{t,x}$, respectively.
Integrating once by parts in time
and using \eqref{eq:product}, we obtain
\[
 \|v-W\|_{L^2_{t,x}}\lesssim Kx+K\lambda\sqrt x+K^2x^{2/3}\lesssim K^2\lambda\sqrt x .
\]
For terminal datum $\xi$, integrate the oscillatory modes in $\int R\cdot\phi$ by parts
$q$ times in time. By \eqref{smooth} this term is $O(K^3\lambda^{2q-1}\sqrt x)=O(K^3x\lambda)$.
Cauchy--Schwarz bounds both mixed products of $W$ and $v-W$ by $O(K^4x\lambda)$.
Since $W=0$ on $[3h/4,h]$, \eqref{terminalstress} bounds the contribution of
$(v-W)^{\otimes2}$ by $K\|v-W\|_{L^2_{t,x}}^2\lesssim K^5x\lambda^2$, proving \eqref{step:mean}.
\end{proof}

A scalar force realizes the stress of Lemma~\ref{stresslemma} modulo $\R I$.
\begin{proposition}\label{i:local}
For any smooth solenoidal drift $Y$ of zero trace on $[0,T]$ and every
sufficiently small $v_0\in V$, there exists a strong solution $v$ with zero
trace of
\begin{equation}\label{i:pert}
 P\N_Y(v)=P(e f),\qquad v(0)=v_0,\qquad f\in C_c^\infty((0,T)\times B),
\end{equation}
such that $v$ vanishes on a final subinterval of $[0,T]$.
\end{proposition}

\begin{proof}
\textit{Step 1.} Evolve linearly without control to $h/4$. By Lemma~\ref{stresslemma}
on $[h/4,h/2]$ in a ball $B'\Subset B$, the zero extension satisfies
$\|\Sigma\|_{C^j}\le C_je^{C_j/h^4}x$.

For $|u|=1$ and $0<|e\cdot u|<1$, choose a unit wave vector $l$ with
\[
 l\parallel e-(e\cdot u)u,\qquad b_l=(I-l\otimes l)e=(e\cdot u)u .
\]
Every nonzero traceless symmetric form changes sign on these vectors.
By compactness, zero lies in the interior of the convex hull of finitely many
$b_l^{\otimes2}$ modulo $\R I$. Omitting opposite
frequencies, we write
\[
 \sum_l a_l^2 b_l^{\otimes2}=\Sigma\pmod{\R I},\qquad
 \|a_l\|_{C^j}\le C_je^{C_j/h^4}\sqrt x .
\]
Indeed, some strictly positive combination of these tensors is a multiple of $I$.
Varying the weights of a linearly independent subset represents $\Sigma/(C_0e^{C_0/h^4}x)$ with positive weights
for large $C_0$, even under small smooth perturbations of the generators.
We rescale the square roots and apply a cutoff supported in $(h/8,5h/8)\times B$
and equal to one near $\supp\Sigma$. Set
\begin{equation}\label{i:force}
 \begin{aligned}
 \varphi(t,y)&=-\sqrt2\,\lambda^2\sum_l a_l(t,y)
          \cos(l\cdot y/\lambda+t/\lambda^2),\\
 W&=e\Delta\varphi-\nabla\partial_d\varphi,\qquad
 f=(\partial_t-\Delta)\Delta\varphi .
 \end{aligned}
\end{equation}
The leading symbol of $e\Delta-\nabla\partial_d$ at $l$ is $-b_l$, and
modulo gradients
\[
 \Lop_Y W=ef+R,\qquad R=Y\cdot\nabla W+W\cdot\nabla Y .
\]
In $R_j$ only slow factors depend on time, so spatial differentiation implies
\eqref{i:res}. Each time derivative of the cosine costs $\lambda^{-2}$. By \eqref{strong} around $W$, \eqref{i:pert} has a solution $v$ with
\[
 \|v\|_\E+\|f\|_{C^m}\le K\sqrt x\,\lambda^{-2(m+1)}
 =Kx^{7/18}.
\]
Amplitude derivatives and integration by parts on nonconstant modes gain a
factor of $\lambda$ by smoothing. The mean stress cancels the initial pairing
by Lemma~\ref{stresslemma}, so by Lemma~\ref{onecorrection} we deduce
\begin{equation}\label{i:step}
 \|v(h)\|_V\le K^6x\lambda=K^6x^{1+1/q}.
\end{equation}

\textit{Step 2.} Choose increasing $j_m$ with $\sum_{j\ge j_2}h_j<T$ so that for $j\ge j_m$,
\begin{equation}\label{i:grow}
 h_j=j^{-2},\qquad r_j=e^{-j^9},\qquad
 K_m(h_j)^6r_j^{1/q}\le r_{j+1}/r_j\le2^{-j}.
\end{equation}
Indeed, $\log K_m(h_j)$ and $(j+1)^9-j^9$ are $O_m(j^8)$. For $\|v_0\|_V\le r_{j_2}$
use order $m$ for $j_m\le j<j_{m+1}$, stopping at zero error. By \eqref{i:step} the error is at most $r_j$.
At step $j$, $\|f\|_{C^m}\le K_m(h_j)r_j^{7/18}\le K_m(h_j)^6r_j^{1/q}\le2^{-j}$, ensuring convergence in each $C^k$.
\end{proof}

\begin{proof}[Proof of Theorem~\ref{interior}]
By \cite[Corollary 6 and proof]{HLZ} and smoothing, density in $V$ for regular
data reduces to $L^4$ approximation before a fixed interval without control. We use
\cite[Proposition 16]{HLZ} in three dimensions and adapt \cite[Lemma 20]{HLZ} in the plane.

Suppose $w\in L^2(S)^2$ annihilates $\Tr P(ef)$ for every $f\in C_c^\infty(B)$.
Neumann regularity provides a zero-mean representative $h_0\in L^2(D)$ such that
\[
 (h_0,\Delta\psi)=(w,\nabla_S\psi)_S \qquad (\partial_n\psi=0\text{ on }S).
\]
Interior tests show $h_0$ is harmonic. For $\Delta\psi=\Div(ef)=\partial_2 f$,
the Helmholtz projection subtracts the gradient of the Neumann solution, so
$\partial_2 h_0$ vanishes in $B$ and hence on $D$. Thus $h_0$ is affine in the
first coordinate, and by Green's formula,
\[
 (w,\nabla_S\psi)_S=-\partial_1 h_0\int_S \psi n_1\,dS .
\]
By normal extension and duality, the $L^2(S)^2$ closure of $\{\Tr P(ef)\}$ contains every
smooth surface gradient with this integral zero, and every arc of $S$ supports
such a nonzero gradient. In \cite[Lemma 20]{HLZ} the sine and cosine stress
tests leave only horizontal translations, excluded by tangency, while the
collar and Sobolev bounds of \cite[Lemma 18]{HLZ} remain valid in the plane.

Choose a common smooth interval $[t_1,t_2]$ with both endpoints admissible as
initial times for the energy inequality
\cite[Section 7.2]{HLZ}. For matching take $[t_1,t_2]\subset(0,\tau)$, with $t_2<t_0$
if $\bar u=0$. For joining as in Remark~\ref{rem:intnorm} take $[t_1,t_2]\subset(a,b)$.
Density provides $\|u(s)-\bar u(s)\|_V<\eta$ at $s=(t_1+t_2)/2$. For small $\eta$,
Proposition~\ref{i:local} on $[s,t_2]$ achieves agreement by time $t_2$.
The energy inequalities add. To approximate regular
targets we start at a regular time before $t_0$, or immediately for data in $V$.
\end{proof}

\subsection{Normal and oblique boundary velocities}\label{normalwave}
To isolate missing traces on a smaller patch, project along $A_0=N$ or
$A_0=e/(e\cdot N)$ (where $|e\cdot N|>1/\sqrt2$),
\begin{equation}\label{proj}
 A_0=N+b,\qquad b\cdot N=0,\quad |b|<1,\qquad
 \Pi w=w_{\tanp}-(w\cdot N)b .
\end{equation}

For a surface chart $s(y)$ take depth $r\ge0$ along $A_0$. Set $\Phi=s(y)+rA_0(y)$.
For a tangential density $a(t,y,r)\in\R^{d-1}$ use the Piola transform
\begin{equation}\label{o:piola}
 F=D\Phi,\qquad J=|\det F|,\quad
 M=F/J,\qquad (\TT a)\circ\Phi=M(\partial_r a,-\Div_y a).
\end{equation}
Mixed derivatives cancel, so $\TT a$ is solenoidal. At $r=0$ write
$F_0=(Ds,A_0)$, $J_0=\sqrt{\det((Ds)^\top Ds)}$ and $M_0=F_0/J_0$.
Choose $Ds(0)$ orthonormal, so $J_0(0)=1$.
For $A_0=N$, identify $a$ with the tangent field $Ds\,a/J_0$. Then
\[
 \Tr\TT a=J_0^{-1}(Ds\,\partial_r a-N\Div_y a)|_{r=0}.
\]
We take normalized averages over the $2\pi$-periodic fast variables $\theta$, with
\begin{equation}\label{obliquefield}
 \theta=y/\lambda,\qquad z=r/\lambda,\qquad \sigma=t/\lambda^2 .
\end{equation}
At fixed $y$, for $0\ne l\in\mathbb Z^{d-1}$ and $\Omega\in\R$ take $\xi$ tangent with
\[
 (Ds)^\top\xi=l,\quad k=|\xi|,\quad E=\xi/k,\qquad
 \mu=\sqrt{k^2+\ii\Omega},\qquad \Re\mu>0 .
\]
With factor $e^{\ii(l\cdot\theta+(\xi\cdot b)z+\Omega\sigma)}$, the frozen
gradient satisfies
$F_0^\top(\ii\xi+N\partial_z)=(\ii l,\partial_z+\ii\xi\cdot b)$. For trace
$\alpha N+u$ ($u$ tangent), the decaying half-space Stokes mode has amplitude
\begin{equation}\label{o:wave}
 (N-\ii E)v+(u+\ii\alpha E)e^{-\mu z},\qquad
 v=\alpha e^{-kz}+(\alpha k-\ii\xi\cdot u)\frac{e^{-kz}-e^{-\mu z}}{\mu-k},
\end{equation}
with limit $ze^{-kz}$ for the quotient at $\Omega=0$. With primes denoting
$z$-derivatives, the frozen Stokes equations follow from
\[
 p=(\mu+k)(\alpha\mu-\ii\xi\cdot u)e^{-kz}/k,\qquad
 v'+kv=(\alpha k-\ii\xi\cdot u)e^{-\mu z}.
\]
For $(\alpha,u)=(1,b)$ add the conjugate to obtain the real pair $(W_0,p_0)$.
In the mean stress \cite{Riley,IM} the term $-\ii E|v|^2$ has zero real part. Integrating, we obtain
\begin{equation}\label{o:symbol}
 D(l,\Omega)=-\int_0^\infty\avg{W_{0,\tanp}(W_0\cdot N)}\,dz
 =-2\Re\left[\frac{b+\ii E}{\mu+k}
 \left(1+\frac{k+\ii\xi\cdot b}{2\Re\mu}\right)\right].
\end{equation}
As $\Omega\to+\infty$, $\sqrt{\Omega/2}\,D(l,\Omega)\to-b-E$. At $y=0$
zero lies in the interior of their convex hull since $|b|<1$ and lattice directions are dense.
Scale finitely many $l$ to distinct lengths so only conjugate pairs survive
averaging. For large integer $\Omega$, zero remains in the interior of the convex hull
of these $D(l,\Omega)$ on a smaller patch.

We use these waves to cancel the projected trace of a comparison trajectory.
\begin{proposition}\leavevmode\phantomsection\label{o:drive}%
Let $\Gamma_0\subset\Gamma$ be a nonempty relatively open patch. Take $A_0=N$
or $A_0=e/(e\cdot N)$ in \eqref{proj}, where $e$ is a fixed unit vector with $|e\cdot N|>1/\sqrt2$
on $\Gamma_0$. For any smooth solenoidal drift $Y$ on $[0,T]$ ($T>0$)
and every $v_0\in V$, there exists a solenoidal strong solution $v$ with
$v(0)=v_0$, vanishing near $T$, such that
\[
 P\N_Y(v)=0,\qquad \Tr v=A_0 f,\qquad
 f\in C_c^\infty((0,T)\times\Gamma_0).
\]
\end{proposition}
\begin{proof}
\textit{Step 1.} For $Q\Subset\Gamma_0$ in this patch, apply the decomposition of
Proposition~\ref{i:local} at scale \eqref{i:scale} to $U$ from Lemma~\ref{lem:base}(ii)
with cutoff in $(h/32,3h/4)$ to obtain
\begin{equation}\label{o:amp}
 \psi=\Tr U,\quad
 \sum_i a_i^2 D(l_i,\Omega)=-\Pi\psi,\quad \|a_i\|_{C^j}\le C_je^{C_j/h^4}\sqrt x .
\end{equation}
Write $\sum_i a_i(W_0,p_0)_i=(M_0\mathcal B,p_W)$ at frequencies
$(l_i,\Omega)$, with $\mathcal B=(\mathcal B^\parallel,\mathcal B^d)$.
With a smooth collar cutoff $\chi(r)$ equal to one near zero, write in local coordinates
\[
 \mathcal A=-\int_z^\infty\mathcal B^\parallel(\widetilde z)\,d\widetilde z,\qquad
 W=\sqrt\lambda\TT(\chi\mathcal A)
 =\lambda^{-1/2}\chi M\mathcal B+\sqrt\lambda M(\chi'\mathcal A,-\chi\Div_y\mathcal A).
\]
In $\Div_y$, $\theta$ is fixed. By incompressibility $-\Div_\theta\mathcal A=\mathcal B^d$.
The last column of $F$ implies $\Tr W\parallel A_0$. For $f=\Tr(U+W)\cdot N$,
$\int_S(A_0 f)\cdot n\,dS=-\int_S f\,dS=0$ and $\Tr v=A_0 f$, hence
$\Tr(v-W)=A_0(\psi\cdot N)=\psi-\Pi\psi$.
With $R=\Lop_Y W+\lambda^{-3/2}\nabla_x(\chi p_W)$ we obtain
\begin{equation}\label{o:res}
 |W|+\lambda|R|\le Ce^{C/h^4}\sqrt x\,\lambda^{-1/2}e^{-cz},\qquad
 \|f\|_{C^j}\le C_je^{C_j/h^4}\sqrt x\,\lambda^{-1/2-2j}.
\end{equation}
The frozen Stokes equations cancel the terms of order $\lambda^{-5/2}$.
Drift and slow derivatives gain $\lambda$, as do $O(r)$ errors in $F,M$
since $r=\lambda z$ and the modes decay exponentially.

\textit{Step 2.} For smooth solenoidal $\phi$ of zero trace,
\begin{equation}\label{o:test}
 \left|\int_D W^{\otimes2}\mathbin{:}D\phi-
          \int_S\Pi\psi\cdot\partial_N\phi\right|
 \le Ce^{C/h^4}x\lambda\|\phi\|_{C^2}.
\end{equation}
At the wall $D\phi=\partial_N\phi\otimes N$. Depth integration recovers the mean
$\Pi\psi$ by \eqref{o:amp} at each fast time. Freezing, lift errors and spatial integration by parts each gain $\lambda$.

\textit{Step 3.} At the scale \eqref{i:scale} of Lemma~\ref{onecorrection},
lifting and contraction produce $v$ with
\[
 \|v\|_\E+\|f\|_{C^m}\le K\sqrt x\,\lambda^{-1/2-2m}\le Kx^{1/3}.
\]
Taking up to $q$ slow time derivatives of the residual modes and integrating
in depth establishes \eqref{i:res}. In \eqref{step:mean} the mean stress cancels $-\Pi\psi$ up to
\eqref{o:test}. Since $U(h)=0$, we obtain $\|v(h)\|_V\le K^6x\lambda$.
On $[0,T/2]$ the solution of Lemma~\ref{lem:base}(i) with drift $Y$
vanishes on a fixed final interval $I$, $0<|I|\le1$. In either dimension Section~\ref{sec:pulseest}
produces $v$ from $v_0$ with trace $A_0 f$ supported before $I$ and arbitrarily small
$\|v\|_{C(I;L^4)}$. By \eqref{late}, $\|v(T/2)\|_V\le C_I\|v\|_{C(I;L^4)}$, so we iterate on $[T/2,T]$ as in Proposition~\ref{i:local}.
The scalar controls are $-f$ in Theorem~\ref{normal} ($N=-n$)
and $f/(e\cdot N)$ in Corollary~\ref{oblique}.
\end{proof}

\subsection{Finite-energy initial data and nonzero traces}\label{sec:entry}
For $y\in V_\Gamma$ write $u=z+\chi y$ with $\Tr z=0$ and
$\chi(t)$ a smooth monotone ramp between $0$ and $1$. Then
\begin{equation}\label{eq:mild}
 z_t+Az=-\chi'Py+P\Div(\chi Dy-u\otimes u).
\end{equation}
For bounded $z(0)\in H\cap L^4$, unit variation of $\chi$ ensures a common existence time
with $z\in L^2V\cap H^1_tV'$. For fixed $y$, $Pu(t)\to Pu(0)$ uniformly
for $z(0)$ in compact subsets of $H\cap L^4$ with the $L^4$ norm since
\[
 \|Pu(t)-Pu(0)\|_4\le\|(I-S_t)z(0)\|_4+
 \sup_{r\le t}\|(I-S_r)Py\|_4+O(t^{1/8}).
\]

For $u_*\in H_\Gamma$ use the Hilbert norm and skew convection of
\cite[Section 9.3]{HLZ} on $\{y\in V_{\Gamma,n}:\Tr y\in H^{3/2}(S)\}$ to construct a weak trajectory.
Interior tests and smooth normal lifts imply density in $H_\Gamma$.
The energy and time derivative bounds for the Galerkin approximations ensure compactness
\cite{Simon}. The trajectory attains its initial value strongly in $L^2$ and is
continuous in $L^2$ in two dimensions. At a regular time lower the
trace to zero by \eqref{eq:mild} to enter $V$.

\begin{proof}[Proof of Theorem~\ref{normal}\textup{(i)} and Corollary~\ref{oblique}]
For $u_*\in H_\Gamma$ we first reach $V$ as above. For $u_*\in H$ we evolve freely
to a common smooth interval before $\tau$. If $u_*\in V$, we choose it within the local
strong existence time by weak--strong uniqueness. Apply Proposition~\ref{o:drive} with
$Y=\bar u$ and $v=u-\bar u$. In two dimensions the joined solution remains
continuous in $L^2$. We recover the pressure by de Rham's lemma.
\end{proof}

\begin{proof}[Proof of Theorem~\ref{normal}\textup{(ii)}]
By density of $V_{\Gamma,n}$ in $H_\Gamma$, take $y\in V_{\Gamma,n}$ (or
$V_\Gamma$ for full control). Steer to zero and join the free flow from $Py$, with compact
range in $L^4$ near zero. Fix small $h$, then take short flow and ramp times
in \eqref{eq:mild}. Resetting time at $\chi=1$ gives
\[
 \|z(0)\|_4=\|Pu(0)-Py\|_4\le h,\qquad \sup_{[0,h]}\|z\|_4=o(1).
\]
By strong continuity on $V$, the constant stress satisfies
$\|(I-S_t)A^{-1}P\Div(Dy-y^{\otimes2})\|_V\to0$ as $t\to0$, and energy controls
both the initial error and the varying part,
\[
 \|z\|_{L^2V}\le o(\sqrt h)+C\big(h+\|u^{\otimes2}-y^{\otimes2}\|_{L^2_{t,x}}\big)
 =o(\sqrt h).
\]
Choose $t\in(0,h)$ with $\|z(t)\|_V\le h^{-1/2}\|z\|_{L^2V}=o(1)$ and adjust the wait at zero to end at $T$.
\end{proof}

\begin{proof}[Proof of Corollary~\ref{rough}]
Take $a<s<t_1<b$ with $\bar u(s)\in V_\Gamma$. For smooth targets with normal
trace, $\bar u(s)\in V_{\Gamma,n}$, so Theorem~\ref{normal}\textup{(ii)} makes
$w=u(s)-\bar u(s)$ small in $V$. Apply Proposition~\ref{o:drive} on $[s,t_1]$ with $Y=\bar u$.
For general targets, use all components to make $w$ small in $V$ (Remark~\ref{rem:intnorm}).
Extend $w,\bar u$ by zero to $\widetilde D$. Then $w\in V(\widetilde D)$ is small in
$L^{2d-2}$ by embedding and the drift in \cite[(3)]{FC} satisfies \cite[(5)]{FC} with exponent $2$.
By \cite[Propositions 3.1 and 3.2]{FC} the nonlinear problem with control in
$B_{\mathrm{ext}}$ admits $v\in L^2_t V(\widetilde D)\cap H^1_t V(\widetilde D)'$ from $w$ on $[s,t_1]$.
The $L^\infty_t H(\widetilde D)$ weight diverges at $t_1$, so continuity \cite{LM}
implies $v(t_1)=0$. Adding $\bar u$ on $D$ completes the proof.
\end{proof}

\section{Prescribed directions: reduction and endpoint approximation}\label{reduction}
The approximation depends on how the prescribed line meets the wall.

\subsection{Reduction to approximation and correction}
On a coordinate patch $\Gamma_0\Subset\Gamma$ choose a generator $\gamma$ of $L$ smooth on $\overline\Gamma_0$.
If a tangent patch exists, use it with $\gamma=e$ of unit length. Otherwise
take $\gamma=N+b$, $b\cdot N=0$, on a transverse patch. Thus $f$ and $q=|\gamma|f$
have equivalent trace norms for $g=f\gamma$. Use $Q\Subset\Gamma_0$
in Lemma~\ref{lem:base}. Both propositions use smooth zero-flux controls
compactly supported in time and $\Gamma_0$.
\begin{proposition}\label{prop:strongtrain}
On $[0,T]$ ($T>0$), the endpoint of any strong solution from $u_0\in V$ with
zero-flux trace $G\in C_c^\infty((0,T)\times\Gamma_0)$ can be approximated in $V$
by endpoints of strong solutions from $u_0$ whose traces lie along $\gamma$
and vanish on common initial and final intervals.
\end{proposition}

For a smooth free target $Y$ on $[0,h]$, $0<h\le1$, take $K(h)=Ce^{C/h^4}$
with $C$ large and independent of $h,u_0$. Use the control norms of Theorems~\ref{main} and~\ref{tangent}
after zero extension, taking the continuous norm on $[0,h]$.
If $u_0=Y(0)$ take $u=Y$.

\begin{proposition}\leavevmode\phantomsection\label{trans}%
For $u_0\in V$ distinct from $Y(0)$ put $x=\|u_0-Y(0)\|_V$ and take $\lambda=x^{1/13}$
for transverse control or $x^{1/25}$ for tangential control.
If $K(h)\lambda^{1/8}\le1$, there is a strong solution $u$ from $u_0$
with trace along $\gamma$ such that $v=u-Y$ satisfies
\begin{equation}\label{transstep}
 \|v(h)\|_V\le K(h)x\sqrt\lambda .
\end{equation}
Uniformly on subintervals of a fixed smooth target $Y$, both the zero-extended
control and $v$ have norms at most $K(h)\lambda^{3/8}$, where $v$ is measured
respectively in
\[
 C_t L^2\cap L^2_t H^1\cap L^4_{t,x}\quad\text{(transverse)},\qquad
 \E([0,h])\quad\text{(tangential)}.
\]
\end{proposition}
Sections~\ref{profiles}--\ref{proof:tanapprox} prove Proposition~\ref{prop:strongtrain}, and Section~\ref{iterate} proves Proposition~\ref{trans}.

\begin{proof}[Proof of Theorems~\ref{main} and~\ref{tangent} and Corollary~\ref{joining}]
Choose a common regular interval $I$ before $\tau$, or in $(a,b)$ for Corollary~\ref{joining}.
On its first half apply Lemma~\ref{lem:base}(i) to the velocity difference with target
$Y$ as drift. Since $P\N(Y+U)=P\N_Y(U)=0$ and $U$ ends at zero,
Proposition~\ref{prop:strongtrain} brings us within the radius of Proposition~\ref{trans}.
We iterate on the second half using \eqref{i:grow}, since
$\sqrt\lambda\le\lambda^{3/8}\le\lambda^{1/8}\le x^{1/200}$, and sum the controls extended by zero.
On $I$, $u\in L^4_{t,x}$ gives $u_t\in L^2_tV'$. Take $B=\chi u$, $\chi\in C_c^\infty(I)$,
$\chi=1$ near $\supp g$. Testing by $w=u-B$ cancels transport of $w$ and gives equality in \eqref{energy} on $I$.
Join as in Theorem~\ref{interior} and recover pressure by de Rham's lemma.
\end{proof}

\subsection{Transverse pulses and their boundary traces}\label{profiles}
Each quadratic stress in \eqref{pulsevalue} produces an effective tangential velocity. Since pulse
thicknesses are positive, zero must lie in the interior of the convex hull of these velocities.
For smooth $\gamma=N+b$ with $b$ tangent, let $O_j$ rotate by
$(j-1)\pi/2$ in $\R^2$ ($O_j=(-1)^{j-1}$ in dimension two).
For $L_p>0$, $f\in C_c^\infty(\R^{d-1})$ and $0\ne h_p\in C_c^\infty(0,L_p)$,
$h_p\ge0$, set
\begin{equation}\label{copies}
 p_j(\theta,\sigma)=f(d_jO_j^\top\theta)h_p'(\sigma),\qquad
 (d_1,d_2,d_3,d_4)=(1,1,5,5).
\end{equation}
For $a\in\R$ let $U_a(\zeta,\sigma)$ solve with zero initial datum on $\zeta>0$, decaying at infinity,
\[
 (\partial_\sigma-\partial_\zeta^2+a h_p'\partial_\zeta)U_a=0,\qquad
 -\partial_\zeta U_a(0,\sigma)=h_p'(\sigma).
\]
Integration in depth and time defines the scalar moment
\begin{equation}\label{pkt:moment}
 J(a)=\int_0^\infty U_a(\zeta,L_p)\,d\zeta
 =a\int_0^{L_p} h_p'(\sigma) U_a(0,\sigma)\,d\sigma .
\end{equation}
On bounded intervals weighted heat estimates after lifting imply exponential
decay in $\zeta$ for all derivatives since commutators are first order. In an
orthonormal tangent frame at $z\in\Gamma_0$ let $\mathcal R$ have Riesz
symbol $-\ii\xi/|\xi|$. Set
\[
 m_z(fh_p')=\int_{\R^{d-1}} J(f)(b(z)f-\mathcal R f)\,d\theta .
\]

\begin{lemma}\leavevmode\phantomsection\label{lem:packetvectors}%
Given a uniform bound on $|b(z)|$ and an integer $m_0>0$, there exists
$f\in C_c^\infty(\R^{d-1})$ with vanishing moments below order $2m_0$ along every
line parallel to $e_1$ such that the convex hull of $\{m_z(p_j)\}$ contains a
uniform ball about zero.
\end{lemma}
\begin{proof}
From the energy identity at $a=0$ and comparison for $a>0$ we obtain
\[
 J'(0)=\tfrac12\|U_0(\cdot,L_p)\|_2^2+\int_0^{L_p}\|\partial_\zeta U_0\|_2^2\,d\sigma>0,\qquad
 |U_a|\le e^{\sigma-\zeta+ah_p}\max|h_p'e^{-ah_p}|.
\]
The majorant solves the equation with outward normal derivative at least $|h_p'|$.
Since $h_p'=0$ on $\{h_p=0\}$, by compactness $|J(a)|\le e^{L_p}\max |h_p'e^{-ah_p}|\to0$ as $a\to\infty$.

Take $0\le\varphi\not\equiv0$ in $C_c^\infty(B_1(0))$ so small that $J(\varphi)>0$ where $\varphi>0$. As $a\to\infty$,
\[
 f=a\varphi(\cdot+3e_1)+\varphi,\qquad
 (f/a,J(f))\to(\varphi(\cdot+3e_1),J(\varphi))\quad\text{in }L^2,
\]
by dominated convergence. By disjointness and Riesz covariance,
\[
 d_j^{d-1}m_z(p_j)/a\to-O_j\int J(\varphi(\theta))(\mathcal R\varphi)(\theta+3e_1)\,d\theta .
\]
For $\theta,\eta\in\supp\varphi$, $\theta_1+3-\eta_1>1$, so the first Riesz kernel is positive at $\theta+3e_1-\eta$.
The integral has positive first component, so zero is interior to the rotated hull.

Apply $(I-\varrho_R*)^{m_0}$ in the first variable, $\varrho_R=R^{-1}\varrho(\cdot/R)$ with even
$\varrho\in C_c^\infty(\R)$ of integral one. Each multiplier has a double zero. By Young, $f$ changes by
$O(R^{-1/2})$ in $L^2\cap L^\infty$. The convex hull still contains a ball about zero
since $\mathcal R$ is bounded on $L^2$ and $J$ is locally Lipschitz.
\end{proof}

For a pulse of thickness $\delta>0$ at $(t_i,z)$ scale velocities by $\ell\in(0,1]$.
On $D_\ell$ retain $P,A,S_t$ and use the gradient norm on $V_\ell=V(D_\ell)$. For $x\in D$ set
\[
 X=(x-z)/\ell,\quad s=(t-t_i)/\ell^2,\quad
 D_\ell=(D-z)/\ell,\quad S_\ell=\partial D_\ell,\quad\sigma=s/\delta^2 .
\]
Use graphs $s_z$ over $T_zS$ with $s_z(0)=z$ and $Ds_z(0)$ the frame in $m_z$.
Compactness provides a common radius and uniform derivative bounds. Set
\[
 X_\ell(\theta)=\frac{s_z(\ell\theta)-z}{\ell},\qquad
 D^kX_\ell=O(\ell^{k-1})\quad(k\ge1),
\]
with area density $j_\ell$. Integrating $f_j=f(d_jO_j^\top\cdot)$ along $O_je_1$
gives compactly supported $g$ with $\Div_\theta g=f_j$ by the line moments.
On both supports take $\ell$ small so $\ell\theta$ lies in the chart and
$s_z(\ell\theta)\in\Gamma_0$, uniformly for $z$ in compact subsets of $\Gamma_0$. Set
\[
 (f_\ell,g_\ell)\circ X_\ell=(f_j,DX_\ell\,g)/j_\ell,\qquad
 p_{j,\ell}=f_\ell h_p'(\sigma).
\]
Evaluate $N,b$ at $z+\ell X$ and extend $f_\ell,g_\ell,bf_\ell$ by zero on $S_\ell$.
The surface Piola identity gives $f_\ell=\Div_{S_\ell}g_\ell$, so $f_\ell$ has zero mean. For smooth $q$ of zero mean,
let $P_\ell[q]$ be the harmonic gradient with inward component $q$ and set
$\mathcal H_\ell q=(\Tr P_\ell[q])_{\tanp}$. Then
\begin{equation}\label{pkt:neumann}
 \|P_\ell[f_\ell]\|_{H^{k+1}(D_\ell)}
 +\|\mathcal H_\ell f_\ell\|_{H^k(S_\ell)}
 \le C_k\|g_\ell\|_{H^{k+2}(S_\ell)},\qquad k\ge0 .
\end{equation}
Extend $g_\ell$ along normals and take a collar cutoff $\chi=1$ near $S_\ell$.
Equality of the normal traces gives $P_\ell[f_\ell]=(I-P)\TT(-\chi g_\ell)$,
so $\|P_\ell[f_\ell]\|_2\le\|\TT(-\chi g_\ell)\|_2\lesssim \|g_\ell\|_{H^1(S_\ell)}$.
Subtract local means and sum Neumann estimates on unit charts of bounded overlap.
At depth $r$ the half-space Fourier potential $-e^{-|\xi|r}\widehat{f_j}(\xi)/|\xi|$ gives an $L^2$ gradient,
unique by even reflection of the potential difference. Thus in $C^k_{\mathrm{loc}}$ for every $k$,
\begin{equation}\label{pkt:flat}
 u_p=P_\ell[p_{j,\ell}],\qquad
 (\mathcal H_\ell f_\ell)\circ X_\ell\longrightarrow\mathcal R f_j\quad(\ell\to0).
\end{equation}
For $y\in S_\ell$ write $U_{f_\ell}=U_{f_\ell(y)}(\zeta,\sigma)$ and set
\begin{equation}\label{actualmoment}
 \mathbf T=(b f_\ell-\mathcal H_\ell f_\ell)U_{f_\ell},\qquad
 m[p_{j,\ell}]=(b f_\ell-\mathcal H_\ell f_\ell)J(f_\ell)
      =\int_0^{L_p} p_{j,\ell} \mathbf T(y,0,\sigma)\,d\sigma .
\end{equation}
Since $J(0)=0$, the moment is localized. Its integral tends uniformly to $m_z(p_j)$,
so the projected convex hull in $T_zS$ contains the concentric ball of half the radius.

\subsection{Pulse estimates and transverse approximation}\label{sec:pulseest}
For $\sigma\ge L_p$, $p_{j,\ell}$ and $u_p$ vanish and $U_{f_\ell}$ solves the Neumann heat equation.
Take recovery time $\tau=\eps$ on $D$ and $\tau=1$ in Section~\ref{iterate}. Set
\[
 4L_p\delta^2<\tau\le1,\ \ \rho=\operatorname{dist}(X,S_\ell),\ \ \zeta=\rho/\delta,\ \ a(s)=\sqrt{\delta^2+s},
 \ \ q_T=\Div_{S_\ell}\mathbf T(\cdot,0,\sigma).
\]
Thus $\int_{S_\ell}q_T=0$. Extend tangent fields along normals. Use smooth cutoffs
$\chi=1$ near zero supported in half the collar and $\alpha=1$ on $[0,1/4]$ supported in $[0,1/2)$. Put
\begin{equation}\label{pkt:comparison}
 \begin{aligned}
 Z_c&=\TT\big(\rho\chi(\rho/a)\mathcal H_\ell q_T-\chi(\rho)\mathbf T\big),\\
 Z_p&=\delta^{-1}u_p-\alpha(s/\tau)P_\ell[q_T],\qquad Z=Z_p+\alpha(s/\tau)Z_c .
 \end{aligned}
\end{equation}
At the wall $Z_c\cdot N=q_T$ and the first term in $Z_c$ cancels $-\mathcal H_\ell q_T$.
Since $-\partial_\zeta \mathbf T|_{\zeta=0}=bp_{j,\ell}-\mathcal H_\ell p_{j,\ell}$, we get $\Tr Z=\delta^{-1}p_{j,\ell}(N+b)$.

For fixed profiles the following estimates are uniform in $\ell,\delta$ and $\tau$.
On $[0,\tau]$, $|\mathbf T|\lesssim(\delta/a)e^{-c\rho/a}$, with the same bound after
applying $a\partial_\rho$, $a^2\partial_s$ or tangential derivatives.
Use the heat estimates for $\sigma\le L_p+1$ ($a\asymp\delta$),
then the Neumann kernel. For $W=-\delta^{-1}\chi(\rho)\partial_\zeta\mathbf T$, by \eqref{pkt:neumann} we have, with
tangential norms at depth $\rho$ in the first line,
\begin{equation}\label{rec:size}
 \begin{aligned}
 a^2\|W\|_{H^k}+a\|Z_c-W\|_{H^k}&\le C_k\delta e^{-c\rho/a},\\
 \|P_\ell[q_T]\|_{H^k(D_\ell)}&\le C_k\delta/a .
 \end{aligned}
\end{equation}
Depth and time derivatives cost $a^{-1}$ and $a^{-2}$. For the harmonic gradient $Z_p$,
$\N(Z_p)=\partial_s Z_p+\nabla|Z_p|^2/2$. Extend $p_{j,\ell}$ along normals. For $s\le\tau/4$,
integrate $\partial_\rho u_p$ from the wall. Since $W\cdot N=0$, by \eqref{pkt:neumann} and \eqref{rec:size} on each parallel surface,
\[
 \|Z\cdot N-\delta^{-1}p_{j,\ell}\|_{H^k}
 \le C_k(\rho\delta^{-1}\mathbf{1}_{s\le L_p\delta^2}+\delta/a)
 \le C_k(1+\rho/a)\delta/a .
\]
Up to cutoff terms, $(\partial_s-\partial_\rho^2)W+(Z\cdot N)\partial_\rho W=(Z\cdot N-\delta^{-1}p_{j,\ell})\partial_\rho W$.
Including curvature, tangential transport and second derivatives of the smaller fields
implies $\|R\|_{H^k}\le C_k\delta a^{-3}e^{-c\rho/a}$ for $R=\N(Z)-\N(Z_p)$. By Hardy, for $r=2,4$,
\[
 \|Z\|_r\lesssim \delta^{-1}\mathbf{1}_{s\le L_p\delta^2}
                        +\delta a^{-2+1/r},\quad
 \|\nabla Z\|_2\lesssim \delta a^{-5/2},\quad
 \|R\|_{V_\ell'}\lesssim \delta a^{-3/2}.
\]
At $a\asymp\sqrt\tau$ the cutoff adds $\tau^{-1}\alpha'(s/\tau)Z_c=O(\delta a^{-4+1/r})$ in $L^r$; since $ds=2a\,da$,
\[
 \|Z\|_{L^1 L^r}\lesssim \delta,\qquad
 \|\nabla Z\|_{L^2_{s,X}}^2\lesssim \delta^{-1},\qquad
 \|R\|_{L^1 L^r}\lesssim \delta^{1/r}+\delta\tau^{-1+1/(2r)}.
\]
For $\tau=1$ we also have
$\int(\|R\|_{V_\ell'}+\|R\|_{V_\ell'}^2)\,ds\lesssim \delta$.

For smooth solenoidal $\phi$ of zero trace, $Z_p^{\otimes2}$ has zero pairing with
$D\phi$. The other products are $O(\delta^2a^{-4}e^{-c\rho/a})$ in surface $L^1\cap L^4$. Thus
\begin{equation}\label{pulsevalue}
 \int_0^\tau\int_{D_\ell}(Z\otimes Z)\mathbin{:}D\phi\,dX\,ds
 =\delta\int_{S_\ell}m[p_{j,\ell}]\cdot\partial_N\phi(0,\cdot)\,dS_\ell+
 O(\delta^{3/2}\|D\phi\|_{C^1}).
\end{equation}
Indeed the pairing is bounded by $C\delta\sup_{s,\rho}\|D\phi(s,\cdot,\rho)\|_{4/3}$
since $\delta^2\int_\delta^\infty a^{-2}\,da=\delta$.
Smaller terms and freezing gain $a$, leaving $O(\delta^2(1+|\log\delta|))$.
Here $\Tr D\phi=\partial_N\phi\otimes N$,
$(W\otimes\Tr u_p)N=p_{j,\ell}W$ and $(\Tr u_p\otimes W)N=0$. Hence \eqref{pulsevalue} follows by depth integration and \eqref{actualmoment}.

Set $\widetilde t=t/a(t)^2$ and similarly for $\widetilde s$. Since $\|Z(t)\|_\infty\lesssim\delta/a(t)^2$,
duality bounds the kernels for $\Div(Z\otimes w)$ and $\Div(w\otimes Z)$ on $L^r$ up to a constant by
\[
 \frac{\|Z(t)\|_\infty\,dt}{\sqrt{s-t}}
 \lesssim \frac{a(t)}{a(s)}\frac{d\widetilde t}{\sqrt{\widetilde s-\widetilde t}}\le\frac{d\widetilde t}{\sqrt{\widetilde s-\widetilde t}},
 \qquad \int_{\widetilde t}^{\widetilde s}\frac{d\sigma}{\sqrt{(\widetilde s-\sigma)(\sigma-\widetilde t)}}=\pi .
\]
One iteration thus yields a uniformly bounded kernel, so Gronwall applies.

\begin{proof}[Proof of Proposition~\ref{prop:strongtrain} for transverse control]
Let $U$ have trace $G$, with $Y=0$. For Proposition~\ref{o:drive} take $\gamma=A_0$
and $U$ from Lemma~\ref{lem:base}(i) with the given drift $Y$.
For $p(z+\ell X,\sigma)=p_{j,\ell}(X,\sigma)$, scaling by $\ell$
we obtain $m[p](z+\ell X)=m[p_{j,\ell}](X)$. If a tangent field in $L^{4/3}(\Gamma_0)$
pairs nonpositively with all $m[p]$, divide by $\ell^{d-1}$ and let $\ell\to0$
at a Lebesgue point $z$. Its value pairs nonpositively with all $m_z(p_j)$
and vanishes by Lemma~\ref{lem:packetvectors}. By Hahn--Banach separation and a smooth time partition, traces
\[
 (G\cdot N)(N+b)+f,\qquad f=\sum_{j=1}^k c_j(t)m[p_j],\qquad c_j\ge0 ,
\]
approximate $G$ in $C_tL^4(S)$, with $G$ and all $c_j$ zero on common initial and final intervals.
Here $f$ is tangential and we relabel the profiles on $S$. By \eqref{mildcost} on short intervals
the solutions converge to $U$ in $C_tL^4(D)$. Fix one, again denoted by $U$, before choosing $\eps$.
On successive cells $[t_i,t_i+\eps]$ cycle through $j=1,\ldots,k$ and set
\[
 \delta_i=k\eps c_j(t_i),\qquad
 u=U+\sum_i Z_i+w,\qquad \Tr w=-f .
\]
The profiles now lie on the physical boundary, so we use \eqref{pkt:comparison} at $\ell=1$
up to translation. If $\delta_i=0$, set $Z_i=0$ and omit the pulse. Each pulse ends by the cell
midpoint since $\delta_i=O(\eps)$. For $t-t_i\ge r_0>0$, integration by parts and
\eqref{pulsevalue} yield, uniformly in $L^4(D)^d$,
\begin{equation}\label{celllimit}
 \int_0^t S_{t-s}P(-\N_Y(U+Z_i))(s)\,ds=\delta_i \mathcal K(t-t_i)m[p_j]+o(\delta_i).
\end{equation}
Indeed $P(\partial_t-\Delta)u_p=0$, and the remaining trace is tangential,
\[
 \Tr(Z_i-\delta_i^{-1}u_p)=\delta_i^{-1}(bp_j-(\Tr u_p)_{\tanp}).
\]
Its $L^1L^4(S)$ norm is $O(\delta_i)$. Freezing the test and $U+Y$ over the
first $L_p\delta_i^2$ units of time costs $O(\delta_i^3)$. Since $\int h_p'=0$, the frozen trace
pairing and products of $\delta_i^{-1}u_p$ with $U+Y$ vanish on integration.
Integrating in depth,
$\|Z_i-\delta_i^{-1}u_p\|_{L^1L^4}\lesssim \delta_i\eps^{1/8}$.

For completed cells, by the trace bound, \eqref{eq:semigroup} and the slice bound for \eqref{pulsevalue},
\[
 \sum_{t_i+\eps\le t,\ t-t_i<r_0} C\delta_i(t-t_i)^{-7/8}
 \le C_k\int_0^{r_0} s^{-7/8}\,ds .
\]
On the current cell, if $\delta_i>0$, integrate \eqref{rec:size} in depth and time to get
\[
 \|\nabla Z_i\|_{L^1L^4}
 \lesssim \delta_i\left(1+\int_{\delta_i}^\infty a^{-7/4}\,da\right)\lesssim \delta_i^{1/4}.
\]
For $\tau=\eps$, $\|R_i\|_{L^1L^4}\lesssim \delta_i^{1/4}+\delta_i\eps^{-7/8}\lesssim \eps^{1/8}$.
Thus \eqref{mildcost} bounds the contribution of this cell by $C\eps^{1/8}$.
For fixed $r_0$ the errors in \eqref{celllimit} sum to $o(1)$ since $\sum_i\delta_i=O(1)$.
Letting $\eps\to0$ in the cyclic Riemann sums, then $r_0\downarrow0$, we obtain
$\mathcal K*f$ uniformly in time, cancelling the trace term for $w$ with $w(0)=0$.

Group whole cells into $O(T/l)$ blocks of length at most $l$. Suppose $w$
tends to zero in $C L^4$ on earlier blocks. On any initial segment $I$ of the next
block put $M_I=\|w\|_{C(I;L^4)}$. Since $\|Z_i\|_{L^1L^4}\lesssim \delta_i$,
products with $w$ on completed cells in $I$ cost $Cl^{1/8}M_I$ by the same
sum. The drift estimate on the current cell and \eqref{mildcost} give
\[
 M_I\le o(1)+C l^{1/8}(M_I+M_I^2).
\]
Choose $l$ so that $2Cl^{1/8}<1$. Continuity keeps $M_I$ below one, so $M_I=o(1)$.
For each fixed $\eps$ the pulses are smooth and the $L^4$ bound permits continuation.
On a common final interval $u=U+w$ with $w\to0$ in $C_tL^4$ by induction.
Refining the trace approximation ensures convergence there in $C_tL^4$ to the original $U$.
In Proposition~\ref{prop:strongtrain}, \eqref{late} applied to $u-U$ with drift $U$ implies convergence in $V$ at $T$.
\end{proof}

\subsection{Tangential boundary layers and their moments}\label{tanstart}
In the normal chart of Section~\ref{normalwave} ($d=3$), for $g\in C_c^\infty$
of zero flux at each time choose $q_0\in C_c^\infty$ with
\begin{equation}\label{flux}
 \Div_y q_0=-J_0 g\cdot N .
\end{equation}
Subtract from the right side its $y_1$-integral times a function in $C_c^\infty(\R)$
of unit $y_1$-integral. Integrate the difference in $y_1$ and the remainder in $y_2$.
Let $L$ now denote a velocity profile periodic in
$\theta=y/\eps\in\R^2$, decaying exponentially with all derivatives in
$\zeta=r/\eps$. At fixed $y$ put
$\nabla_*=F_0(y)^{-\top}(\nabla_\theta,\partial_\zeta)^\top$ and
$\Delta_*=\nabla_*\cdot\nabla_*$.

For $\nabla_*\cdot L=0$ with zero normal trace put $\mathcal B=(\mathcal B^\parallel,\mathcal B^d)=M_0^{-1}L$
and $\mathcal A=-\int_\zeta^\infty \mathcal B^\parallel(\widetilde \zeta)\,d\widetilde \zeta$. Then
$\Div_\theta \mathcal B^\parallel=-\partial_\zeta \mathcal B^d$ implies $\Div_\theta \mathcal A(0)=0$.
Write $\mathcal A(0)-\avg{\mathcal A}(0)=\nabla_\theta^\perp\varphi$, $\avg\varphi=0$,
with $\nabla^\perp=(-\partial_2,\partial_1)$. Holding $\theta$ fixed in $\nabla_y^\perp$, set
\begin{equation}\label{layerlift}
 \mathcal C_\eps L
 =\eps\TT\big(\chi(r)(\mathcal A+\eps(1+\zeta)e^{-\zeta}\nabla_y^\perp\varphi)\big).
\end{equation}
At $\zeta=0$ this cancels oscillatory divergence and preserves the depth derivative.
Thus in $\eps^{-1}\mathcal C_\eps L$ the wall mean sets the slow tangential trace
and the depth integral sets the normal flux, since
\begin{equation}\label{normalflux}
 (\Tr\mathcal C_\eps L)_{\tanp}=L_{\tanp}(0),\qquad
 J_0 N\cdot\Tr\mathcal C_\eps L
 =\eps\Div_y\int_0^\infty\avg{\mathcal B^\parallel}\,d\zeta .
\end{equation}
Before setting $r=\eps \zeta$ we differentiate all factors, including the matrices, by
\begin{equation}\label{rules}
 \nabla_x=F^{-\top}
 (\nabla_y+\eps^{-1}\nabla_\theta,\partial_r+\eps^{-1}\partial_\zeta)^\top .
\end{equation}

Solve $-\Delta_*U+\nabla_*p=f$, $\nabla_*\cdot U=0$ with the oscillatory part of the trace prescribed.
For the mean integrate from infinity twice for tangential velocity and once
for pressure. For $l\ne0$ put $\xi=F_0^{-\top}(l,0)$, $k=|\xi|\asymp|l|$. Extend $f$ by
zero below the plane. At depth frequency $\eta$ put $\omega=\xi+\eta N$ and take
\[
 \widehat U=|\omega|^{-2}(I-|\omega|^{-2}\omega\otimes \omega)\widehat f,\qquad
 \widehat p=-\ii |\omega|^{-2}\omega\cdot\widehat f .
\]
The steady mode of Section~\ref{normalwave} corrects the trace. Energy implies uniqueness.
Take $0<2\kappa$ below all such $k$. With $\|v\|_*=\sup_{\zeta\ge0}e^{\kappa \zeta}|v|$
and primes denoting $\zeta$ derivatives,
\[
 \sum_{j=0}^2 k^{2-j}\|U^{(j)}\|_*+
 k\|p\|_*+\|p'\|_*\lesssim \|f\|_*+k^2|U(0)|.
\]
After dilation the poles at $\pm\ii$ produce exponential polynomials and the constant term a Dirac mass.
Sum over modes with unit weight for the mean. Convolution in $\ell^1$ bounds convection by
the squared norm. For small oscillatory trigonometric data, the contraction mapping theorem gives a solution of
\[
 -\Delta_*L+(L\cdot\nabla_*)L+\nabla_*P_0=0,\qquad
 \nabla_*\cdot L=0 .
\]
For $\mathcal B=M_0^{-1}L$ the divergence constraint is independent of $y$. At fixed $(\theta,\zeta)$
the same linearization, invertible by smallness, determines each parameter derivative
from differentiated data and lower derivatives. By induction we obtain uniform bounds
at every order, reducing $\kappa$ to absorb powers of $\zeta$.

For $v=L\cdot N$, $u=L-vN$, incompressibility and decay imply $\avg v=0$. Averaging the tangential equation and integrating from infinity, we have
\begin{equation}\label{mean}
 \avg u'=\avg{vu},\qquad
 \left(\avg u(0),\int_0^\infty\avg u\,d\zeta\right)
 =-\int_0^\infty(1,\zeta)\avg{vu}\,d\zeta .
\end{equation}
For cosines, parity cancels the quadratic mean. Set $E=\xi/k$, $E^\perp=N\times E$,
$e=c_1E+c_2E^\perp$. Depth integration and Stokes inversion of a divergence each gain $k^{-1}$.

\begin{lemma}\leavevmode\phantomsection\label{lem:pulserank}%
In suitable coordinates take $\Lambda=\{(1,\pm1),(5,\pm5)\}$ and
$b=(b_l)_{l\in\Lambda}$. Prescribe only the oscillatory trace
\[
 L(\theta,0)-\avg L(0)=e\sum_{l\in\Lambda}\big(a\cos(l\cdot\theta)+b_l\cos(2l\cdot\theta)\big).
\]
The pair of moments $\mathcal M(a,b)$ in \eqref{mean} vanishes for $b=0$.
Its leading cubic term is $-a^2\sum_l b_l(H_l,Q_l)$ with a uniformly invertible
matrix of columns $(H_l,Q_l)$.
\end{lemma}
\begin{proof}
For $b=0$ reflection about $(\pi/2,0)$ with tangential reversal preserves the data
and cancels both means. Resonances have ratios $1:1:2$ on one diagonal.
At unit wave number and amplitudes put $\vartheta=l\cdot\theta$. For the linear and quadratic
terms, indexed by $1,2$, write
\[
 \begin{aligned}
 (u\cdot E,v,u\cdot E^\perp)&=(\psi_\zeta,-\psi_\vartheta,w),\\
 (\psi_1,w_1)&=(c_1\zeta,c_2)h,\qquad h=\sum_{j=1}^2 e^{-j\zeta}\cos(j\vartheta).
 \end{aligned}
\]
Taking the planar curl and the $E^\perp$ component of the momentum equation, we have
\[
 (\Delta^2\psi_2,\Delta w_2)
 =(\psi_{1,\zeta}\partial_\vartheta-\psi_{1,\vartheta}\partial_\zeta)
       (2c_1 h_\zeta,c_2h).
\]
Only $\sin\vartheta$ and $\sin 2\vartheta$ contribute. Their coefficients in $(\psi_2,w_2)$
are the componentwise products of $(c_1^2/64,c_1c_2/64)$ with the respective pairs
\[
 (3-2\zeta,4)e^{-\zeta}-(3+4\zeta,4)e^{-3\zeta},\qquad (2\zeta^2,8\zeta)e^{-2\zeta}.
\]
Both satisfy the no-slip condition. Applying the two operators yields
$(c_1^2(3-4\zeta),-c_1c_2/2)e^{-3\zeta}$ and $(c_1^2,-c_1c_2/2)e^{-2\zeta}$, respectively.
By orthogonality,
\[
 128 e^{4\zeta}\avg{v_1u_2+v_2u_1}
 =3c_1^2\big[(1+4\zeta^2-e^{2\zeta})e+2\zeta(c_1E+c_2e^{2\zeta}E^\perp)\big].
\]
Using $\int_0^\infty \zeta^n e^{-j\zeta}\,d\zeta=n!/j^{n+1}$ and restoring the wave number $k$, we obtain
\begin{equation}\label{eq:limitingcolumn}
 (H_l,Q_l)=\left(\frac{9c_1^2c_2}{1024 k^2}E^\perp,\quad
       \frac{-3c_1^3 E+39c_1^2c_2 E^\perp}{4096 k^3}\right).
\end{equation}

With $e$ the first axis at $y=0$, $c_1=|c_2|=1/\sqrt2$ and $c_2E^\perp=e-c_1E$.
For $l=(1,\pm1)$ the shears are orthogonal and the fluxes proportional to $(-3,39)$
and $(39,-3)$ in the diagonal basis. Since $5^3(H_{5l},Q_{5l})-(H_l,Q_l)=(4H_l,0)$
by \eqref{eq:limitingcolumn}, the four columns are independent at $y=0$ and hence nearby.
\end{proof}
\subsection{Endpoint approximation for tangential control}\label{proof:tanapprox}
\begin{proof}[Proof of Proposition~\ref{prop:strongtrain} for tangential control]
\textit{Step 1.} Fix $\eta>0$ and solve \eqref{flux} once for $G$. Initially $U$ is the solution
with trace $G$. At each step multiply $a$ by a smooth cutoff in $(t,y)$ of compact support
equal to one near $\supp q_0\cup\supp\Tr U$. There we solve for $\beta\in\R^4$ in two stages,
\[
 \begin{aligned}
 a&=a_*,& \mathcal M(a,a\beta)&=(0,M_0(q_0,0)/n_0),\\
 a&=A_*\eps^{1/3},& \mathcal M(a,a\beta)&=(-\eps(\Tr U)_{\tanp},0).
 \end{aligned}
\]
By \eqref{normalflux} each of the $n_0$ normal steps adds $J_0^{-1}\Div_y q_0/n_0=-G\cdot N/n_0$
to the inward normal velocity. The last step cancels the slow tangential trace,
leaving oscillations along $e$. By Lemma~\ref{lem:pulserank},
$a^{-3}\mathcal M(a,a\beta)$ extends smoothly at zero to
$-\sum_l\beta_l(H_l,Q_l)$, locally invertible in $\beta$ uniformly on a smaller
closed patch. Fix a small $a_*$ and then a large integer $n_0$.
After the normal steps choose $A_*$ large. The normalized data are then small,
with $(-(\Tr U)_{\tanp}/A_*^3,0)$ in the final step. The inverse fixes zero, so $\beta$ extends smoothly by zero. In $C_U$ and $O_U$, constants may depend on $U$ but not on $\eps$.

\textit{Step 2.} To reduce the residual, set
\[
 W=\eps^{-1}\mathcal C_\eps(L+\eps Z),\qquad
 p_W=\eps^{-2}\chi(P_0+\eps P_1).
\]
In $\N(U+W)-\N(U)+\nabla p_W$ the cell equation cancels the $\eps^{-3}$ terms.
With profiles fixed and $Z=P_1=0$, one slow spatial derivative in \eqref{rules},
the first corrections to the geometry and lift, and $U\cdot\nabla W$ form the
coefficient $F_1$ of $\eps^{-2}$. To cancel it we solve
\begin{equation}\label{linlayer}
 -\Delta_* Z+(L\cdot\nabla_*)Z+(Z\cdot\nabla_*)L
                  +\nabla_*P_1=-F_1
\end{equation}
by linearized inversion with zero fast divergence and vanishing oscillatory trace.
Normalize $P_0,P_1$ by decay.
With no fast time, $W_t,W\cdot\nabla U$ are $O_U(\eps^{-1}e^{-\kappa \zeta})$.
Decay absorbs powers of $\zeta$ in the Taylor and cutoff errors, so the residual
and its time derivative satisfy the same bound, hence are $O_U(\sqrt\eps)$ in $V'$ by Hardy.

For $\mathcal A_Z=-\int_\zeta^\infty(M_0^{-1}Z)^\parallel(\widetilde\zeta)\,d\widetilde\zeta$, restore the normal trace by
subtracting $\eps\avg{\mathcal A_Z}(0)$ from $\eps \mathcal A_Z$ inside the cutoff. Only in the final
step subtract also $r\partial_\zeta\avg{\mathcal A_Z}(0)$ to cancel the tangential mean.
Here smooth inversion bounds the slow derivatives of $\beta$, so $a,a\beta,L,F_1,Z,P_1$
are $O_U(\eps^{1/3})$ with all slow derivatives. As the wall means vary slowly, $\TT$ retains
$\eps$ in the first term but differentiates $r$ in the second,
leaving $O_U(\eps^{1/3})$. Products of trace corrections
with the layer are bounded in $C^1_t L^2_x$ by
\[
 C_U\sqrt\eps\max\{\eps\cdot\eps^{-1},\eps^{1/3}\cdot\eps^{-2/3}\}
 =C_U\eps^{1/6}.
\]
We still denote the corrected field by $W$. Thus
\[
 \|\N(U+W)\|_{C^1 V'}\le C_U\eps^{1/6},\qquad
 \|rW\|_\infty\le Ca_*+o(1),\qquad \|rW_t\|_\infty\le C_U .
\]

\textit{Step 3.} Solve for $u$ with the initial value and trace of $U+W$.
Then $w=u-U-W$ has zero trace and vanishes near $0$ by uniqueness since $W=0$ there.
For fixed $\eps$, parabolic regularity for positive times with smooth traces
yields $w_t\in L^2_tV$ locally on the interval of strong existence. Testing the
differentiated equation by $w_t$, we absorb layer convection by Hardy since
$\|rW\|_\infty$ is small. For small $\|w\|_V$ we also absorb
\[
 |((w_t\cdot\nabla)w,w_t)|=|((w_t\cdot\nabla)w_t,w)|\lesssim\|w\|_V\|w_t\|_V^2 .
\]
Since $U_t,rW_t$ are bounded on $\supp w$, drift derivatives yield $C_U\|w\|_V$ in $V'$. Thus
\[
 \frac d{dt}\left(\|w_t\|_2^2+\int_0^t\|w_t\|_V^2\,ds\right)
 \le C_U\left(\eps^{1/3}+\|w_t\|_2^2+\|w\|_V^2\right).
\]
Since $\|w(t)\|_V^2\le t\int_0^t\|w_t\|_V^2$, by Gronwall's inequality
$\|w\|_{C V}\le C_U\eps^{1/6}$. By continuity and the $L^\infty_t L^4_x$ bound
the solution extends to $T$ for small $\eps$. Since $W(T)=0$, choose $\eps$ so
$\|u(T)-U(T)\|_V<\eta/(n_0+1)$ and replace $U$ by $u$ for the next step.
\end{proof}
On larger patches partition $Ds\,q_0/J_0$ before taking surface divergence
to preserve zero flux on each piece. Then partition and cancel the slow tangential trace.

\section{Correction by four pulses at each node}\label{iterate}
For Proposition~\ref{trans} let $G$ be the trace in Lemma~\ref{lem:base}(ii) with drift $Y$ and initial value $u_0-Y(0)$.
In the transverse case set $\mathbf d=G-(G\cdot N)(N+b)$, $\mathbf q=0$.
In the tangential case set $\mathbf d=G_{\tanp}$, $\mathbf q=Ds\,q_0/J_0$
with $q_0$ from \eqref{flux} for $-G$, so $\Div_S\mathbf q=G\cdot N$.
For fixed $Y$ and profiles, $C$ and the implicit constants are uniform in $h,\lambda$, nodes, amplitudes and unit adjoint data.

\subsection{The boundary integral and the mesh}
Take $\Tr v=G-\mathbf d+n\Div_S\mathbf q+\sum_i g_i$.
Let $(\phi,\pi)$ solve the adjoint system of Section~\ref{base} with drift $Y$
and unit datum $\phi(h)=\xi\in V'$. Set $\mathbf H=\partial_N\phi$, with $C^1$ norm
on the rectangle below. Subtract the solution of Lemma~\ref{lem:base}(ii)
from $v$ and integrate by parts to obtain
\begin{equation}\label{transpair}
\begin{aligned}
 \langle\xi,v(h)\rangle
 &=\int_0^h\int_D v^{\otimes2}\mathbin{:}D\phi\,dx\,dt
  +\sum_i\int_0^h\int_S g_i\cdot(\mathbf H+\pi n)\,dS\,dt-I,\\
 I&=\int_0^h\int_S (\mathbf d\cdot \mathbf H+\mathbf q\cdot\nabla_S\pi)\,dS\,dt .
\end{aligned}
\end{equation}
Cover $\supp\mathbf d\cup\supp\mathbf q$ by a rectangle in $Q$ times $[h/32,5h/8]$. In each of $m/97$
equal cells per axis use $97$ Gauss nodes to integrate $I$ and interpolate $\mathbf H$.
Number the $4m^2$ pulses $i=(t_*,z,j)$
at $t_*$ by $k=1,\ldots,4m^2$, with $1\le j\le4$, and set
\[
 \ell=\lambda^4,\qquad m=97\lceil\lambda^{-1/24}\rceil,\qquad t_i=t_*+4k\ell^{3/2}.
\]
The largest delay is $16m^2\ell^{3/2}\le\ell=o(h/m)$.
By \eqref{smooth} and \eqref{eq:lin}, choose $K$ so $C_h=K(h)^{1/4}$ bounds $h^{-1}$, $Ch^{-M}$ in \eqref{terminalstress} and $h^{-1}$ times the
$C^{98}$ norms of $\phi,\pi,\mathbf d/x,\mathbf q/x$ up to $3h/4$. Differentiating the degree $96$ interpolant
costs $Cm/h$ on Taylor errors of size $hC_hm^{-97}$.
The Gauss rule is exact on the degree $11$ Taylor polynomial of
$J_0(\mathbf d\cdot\mathbf H+\mathbf q\cdot\nabla_S\pi)$.
We include $J_0$ in $\varpi$. Since $m^{-96}\le\ell$ and $m^{-12}\le\sqrt\lambda$,
\begin{equation}\label{meshbounds}
 \begin{gathered}
 \|\mathbf H\|_{C^1}\le Ch^{-1}m\max_{t_*,z}|\mathbf H(t_*,z)|+C_h\ell,\qquad 0<\varpi(t_*,z)\lesssim m^{-3},\\
 \Bigl|I-\sum_{t_*,z}\varpi(t_*,z)(\mathbf d\cdot \mathbf H+\mathbf q\cdot\nabla_S\pi)(t_*,z)\Bigr|
 \le C_h^2 x\sqrt\lambda .
 \end{gathered}
\end{equation}

\subsection{One profile for both corrections}\label{shared}
Use $X=(X',X_3)$ in the frame $(e,N\times e,N)$ at $z$ with any unit tangent $e$
for transverse control. In $X_3>0$ let $U_j$ solve $(U_j)_s-\Delta U_j+\nabla p=0$
with trace $e p_j(X',s)$ from \eqref{copies}. Let $V_j$ be the Stokes response to
$-\Div(U_j^{\otimes2})$ with zero trace. Both vanish for $s\le0$.
Normalize $p$ by spatial decay for each $s$.
Decay ensures $U_j^{\otimes2}\in L^2_{s,X}$, hence an energy solution $V_j$.
On finite intervals the energy identity in $C_s L_X^2\cap L^2_s H_X^1$
implies uniqueness first for $U_j$, then for $V_j$.
\begin{lemma}\label{flatcolumns}
The profiles in Lemma~\ref{lem:packetvectors} can be chosen so that the
$4\times4$ matrix $\mathbf M$ with columns
\[
 (H_j,Q_j)=\int_{\R^3_+\times\R} (1,X_3)
 \big((U_j)_3(V_j)_{\tanp}+(V_j)_3(U_j)_{\tanp}\big)\,dX\,ds
\]
is invertible. At every time $(U_j)_3(U_j)_{\tanp}$ integrates to zero on horizontal planes.
$U_j$ and its pressure decay through order four as $(1+|X|+|s|)^{-40}$.
\end{lemma}
\begin{proof}
\textit{Step 1.} Set $\zeta=X_3$. For trace $e$ in \eqref{o:wave} and real $h_p'$, conjugate symmetry in $\Omega$
yields real tangential and imaginary normal multipliers after the inverse Fourier
transform in time. Parseval implies cancellation at each $s,\zeta$. For decay use
\[
 \frac{e^{-k\zeta}-e^{-\mu \zeta}}{\mu-k}
 =\zeta\int_0^1 e^{-((1-t)k+t\mu)\zeta}\,dt .
\]
For physical derivatives through order four, frequency derivatives and depth weights
through order forty cost a polynomial in $1+k+k^{-1}+|\Omega|$. In Lemma~\ref{lem:packetvectors} take $m_0$
at least forty greater than its degree. For horizontal frequency $\xi$, the factor $|\xi\cdot O_je_1|^{2m_0}$ permits integration by parts.
An energy estimate from $-\infty$ implies causality.

\textit{Step 2.} For a nonnegative function $\varphi\in C_c^\infty(0,1)$ set
\[
 \psi(s)=2\varphi(2s)-\varphi(s-1),\qquad h_p'=R^{-1}\psi(\cdot/R),\qquad L_p=2R .
\]
Then $h_p(s)=\int_0^{s/R}\psi(t)\,dt\ge0$ and $\int\psi^3=3\int\varphi^3$.
Choose $\chi\in C_c^\infty(\R^2)$ with $\int\chi^3\int\psi^3=1$ and set
\[
 l=(1,1),\qquad f_R=(-\partial_1^2)^{m_0}\left[
  \chi(X'/R)\sum_{n=1}^2 n^{-2m_0}\cos(nl\cdot X')\right].
\]

\textit{Step 3.} First use $f_R$ alone. Take three Stokes modes $u_i$ with boundary amplitude $e$,
horizontal wave numbers $k_i=|\xi^{(i)}|$ and space-time frequencies summing to zero.
Let $\widehat V$ be the zero-trace Stokes response to $-\Div(u_1\otimes u_2)$ at the sum of the first two frequencies.
By energy, Hardy and $|u_i|\lesssim (1+k_i\zeta)e^{-k_i\zeta}$, we have
\[
 \|\widehat V/\zeta\|_{L^2_\zeta}\le2\|u_1\otimes u_2\|_{L^2_\zeta}\lesssim k_1^{-1/2},\qquad
 \|\zeta(1+\zeta)u_3\|_{L^2_\zeta}\lesssim k_3^{-3/2}+k_3^{-5/2}.
\]
The product bounds both moments. Set $\xi^{(i)}=d_jO_j(n_i l+\eta_i/R)$, $\Omega_i=\sigma_i/R$, $n_i\in\{\pm1,\pm2\}$.
The amplitudes and Jacobian multiply to $(R^2/d_j^2)^3d_j^4/R^6=d_j^{-2}$.
Near zero, $|\xi^{(i)}\cdot O_je_1|^{2m_0}\le k_i^{2m_0}$, and
$\widehat\chi(\eta_i)\widehat\psi(\sigma_i)$, $i=1,2$, absorb polynomial growth.
For fixed $\eta_1,\eta_2$, $\eta_3=-\eta_1-\eta_2-Rl\sum_i n_i$, so $\sum_i n_i\ne0$ implies
$|\eta_3|\to\infty$ and $\widehat\chi(\eta_3)\to0$. For permutations of $\pm(1,1,-2)$,
$n_i^{-2m_0}(\xi^{(i)}\cdot O_je_1/d_j)^{2m_0}=(1+\eta_i\cdot e_1/(Rn_i))^{2m_0}\to1$.
Coercivity implies the steady limit ($\Omega_i\to0$, $k_i\to d_j|n_i l|>0$).
Since $(H_l,Q_l)$ in \eqref{eq:limitingcolumn} is even in $l$, Fourier inversion and dominated convergence yield, for $e=e_1$ and $N=e_3$,
\[
 (H_j,Q_j)\longrightarrow d_j^{-2}(H_{d_jO_jl},Q_{d_jO_jl})\qquad(R\to\infty).
\]
Lemma~\ref{lem:pulserank} provides independence. Fix $R$ large and take $f$ from Lemma~\ref{lem:packetvectors} for this $h_p$.
For $f+t f_R$ the cubic columns have independent leading coefficients, so $\det\mathbf M$ has
degree $12$. Choose $t$ small so the hull contains a ball about zero and $\det\mathbf M\ne0$.
\end{proof}

\subsection{Pulse scaling}
For tangential control replace the graph in Section~\ref{profiles} by the flow of $e$ from the
integral curve of $N\times e$ through $z$. Then $\partial_1X_\ell=e(y)$, with uniform bounds by compactness.
In either chart $y=s_z(\ell\theta)$ and $dS=\ell^2j_\ell\,d\theta$. For amplitude $\alpha_i$ and $0<\tau_i\le1$ set
\[
 s_i=(t-t_i)/\ell^2,\qquad
 g_i(t,y)=\frac{\alpha_i}{\ell j_\ell(\theta)}p_j(\theta,s_i/\tau_i)\,\gamma(y) .
\]
Extend $g_i$ by zero off the chart. In the flux $j_\ell$ cancels. Use $s=s_i$ locally,
rotating back and translating by $(t_i/\ell^2,z/\ell)$ before summing in $(t/\ell^2,x/\ell)$ with $x\in D$.
For $t\le3h/4$, $|D_\theta^6(\gamma\cdot(\mathbf H+\pi n))|\lesssim C_h\ell^6$.
The line moments through order five imply
\[
 \left|\int_0^h\int_S g_i\cdot(\mathbf H+\pi n)\,dS\,dt\right|\lesssim C_h|\alpha_i|
 \ell^{-1}\ell^2(\ell^2\tau_i)\ell^6=C_h|\alpha_i|\tau_i\ell^9 .
\]
Rescaling to $(s,X)$ multiplies stress pairings by $\ell^3$. For the bounded physical
drift $Y$ in $(s,X)$, let $w$ solve $P\Lop_{\ell Y}w=P(F+\Div(\Sigma_1+\Sigma_2))$ with zero trace. Up to $h/\ell^2$,
\begin{equation}\label{commoninverse}
 \|w\|_{L^2_{s,X}}\lesssim \|w(0)\|_{V_\ell'}+\|F\|_{L^1 V_\ell'}
 +\|\Sigma_1\|_{L^1 L^2}+\|\Sigma_2\|_{L^2 L^{6/5}}.
\end{equation}
Test the adjoint with unit $L^2$ source and zero terminal data by $A\phi$.
The drift adds $C\ell\|\nabla\phi\|_2\|A\phi\|_2$, so by Young's inequality and
Gronwall, $\sup_s\|\nabla\phi\|_2^2+\int\|A\phi\|_2^2\,ds\lesssim e^{C\ell^2(h/\ell^2)}\lesssim 1$.
Scaled Stokes regularity and Sobolev bound $\nabla\phi$ in $L^2 L^6$, implying
\eqref{commoninverse} by duality. In the last norm H\"older absorbs products
with small $L^\infty_s L_X^3$ factors.

\subsection{Transverse correction}\label{proof:transstep}
With unit recovery time, $\alpha_i=\delta_i^{-1}$ and $\tau_i=\delta_i^2$, choose $\delta_j=\delta_{(t_*,z,j)}$ at each node so that
\begin{equation}\label{weights}
 \ell^3\operatorname{pr}_{T_zS}\sum_{j=1}^4\delta_j\int_{S_\ell}m[p_{j,\ell}]\,dS_\ell=\varpi(t_*,z)\mathbf d(t_*,z),
 \qquad \lambda^{9/8}\le\delta_j\lesssim C_h\lambda^{9/8} ,
\end{equation}
where $\operatorname{pr}_{T_zS}$ projects onto $T_zS$. As $x=\ell^3\lambda$, $\ell^{-3}\varpi|\mathbf d|\lesssim C_hm^{-3}\lambda\lesssim C_h\lambda^{9/8}$.
Start with $\delta_j=\lambda^{9/8}$. By Lemma~\ref{lem:packetvectors} and \eqref{actualmoment}
the hull contains a fixed ball about zero, so convex combinations supply
nonnegative increments of sum $O(C_h\lambda^{9/8})$.
Since $C_h\lambda^{1/8}\le K(h)^{-3/4}$, we get $\delta_j\le\lambda$ for large $K(h)$
and $\sum_i\delta_i\lesssim m^3C_h\lambda^{9/8}\lesssim C_h\lambda$.

\begin{proof}[Proof of Proposition~\ref{trans} for transverse control]
\textit{Step 1.} Write $\ell v=Z+w$, $Z=\sum_i Z_i$ from \eqref{pkt:comparison}.
For $U$ solving the nonlinear problem with data $(u_0,G-\mathbf d)$, by lifting, stability and smoothing we have
$\|U-Y\|_\E\le K(h)x$ and $\sup_{t\ge h/32}\|U(t)\|_\infty\lesssim1$. The remainder $w_0(s,X)=\ell(u-U)-Z$
has zero trace and vanishes before the pulses. Since these are disjoint, \eqref{commoninverse} applies with drift $\ell U$ and
\[
 F=-\sum_i R_i,\qquad \Sigma_1=-Z\otimes(\ell U+w_0)-(\ell U+w_0)\otimes Z,\qquad
 \Sigma_2=-w_0^{\otimes2}.
\]
By Section~\ref{sec:pulseest}, $\|R_i\|_{L^1V_\ell'}+\|Z_i\|_{L^1L^r}\lesssim \delta_i$.
For $\Sigma_1$ in $L^1L^2$ use $r=2$ with $\ell U$ and $r=4$ with $w_0$.
Set $M_r=\|w_0\|_{C L^r}$. If $M_2$ and $M_4$ are small, the bound
$\|w_0\|_{C L^3}\le M_2^{1/3}M_4^{2/3}$ lets us absorb $\Sigma_2$ in $L^2L^{6/5}$. Thus
\[
 \|w_0\|_{L^2_{s,X}}\lesssim (1+\ell+M_4)\sum_i\delta_i\lesssim C_h\lambda\le K(h)\lambda\le \lambda^{7/8}.
\]
By scaled duality as in \eqref{eq:semigroup}, differentiation costs $t^{-1/2}$ and interpolation $t^{-3/8}$. Thus
\[
 \|S_tP\Div Q\|_r\lesssim t^{-7/8}\|Q\|_p,\qquad (p,r)=(4/3,2),(2,4),\qquad 0<t\le3.
\]
Pulses last at most $1/2$ and start at least $4\ell^{-1/2}$ apart. In $[s-3,s]$ let a cutoff
on $w_0$ rise from zero to one over a unit interval without pulses. Its derivative contributes
$O(\|w_0\|_{L^2_{s,X}})$ since $t^{-3/8}\in L^2(0,3)$. By Section~\ref{sec:pulseest},
$\|R_i\|_{L^1 L^r}\lesssim \delta_i^{1/r}\le \lambda^{1/r}$. With $\ell\|U\|_\infty\|Z_i\|_r\lesssim \ell/\delta_i$,
Gronwall's inequality in $s_i/(\delta_i^2+s_i)$ gives
\[
 M_r\le C(\lambda^{7/8}+\lambda^{1/r}+
           \ell\lambda^{-9/8}+(\ell+M_4)M_r).
\]
Absorbing the last term gives $M_r\lesssim \lambda^{1/r}$, which permits continuation. Testing by $w_0$
cancels transport of $w_0$. For $s_i\ge0$, $|Z_i|\lesssim \delta_i/(\delta_i^2+s_i)$ bounds $Z_i$ in $L^2_sL^\infty_X$, so
\[
 \int\|\nabla w_0\|_2^2\,ds\lesssim \ell^2\|w_0\|_{L^2_{s,X}}^2+
 \sum_i(\delta_i+\ell^2+M_2^2)\lesssim m^3\lambda .
\]
In $L^2_sH^1_X$, $C L^2$ and $C L^4$, by scaling $w-w_0=\ell(U-Y)=O(K(h)\ell^{-3/2}x)=O(\lambda^6)$.

\textit{Step 2.} In \eqref{pulsevalue} use $\ell^{-1}\phi(t_i+\ell^2s,z+\ell X)$. Freezing $D\phi$ at
$(t_*,z)$ costs $O(C_h\ell)$, so the contribution of $Z_i^{\otimes2}$ to \eqref{transpair} is
\[
 \ell^3\delta_i\,\mathbf H(t_*,z)\cdot\int_{S_\ell}m[p_{j,\ell}]\,dS_\ell
 +O\big(C_h\ell^3\delta_i(\sqrt{\delta_i}+\ell)\big).
\]
The four main terms cancel the quadrature term by \eqref{weights}. By $M_2$ and $\|Z_i\|_{L^1L^2}\lesssim\delta_i$,
the mixed terms are $O(C_h\ell^3\delta_i\sqrt\lambda)$. On the last quarter $w=\ell v$ is small in $C L^3$
by interpolation, so \eqref{terminalstress} applies to $w/\ell$. Including trace and quadrature errors, we find
\[
 |\langle\xi,v(h)\rangle|\lesssim C_h\ell^3\big((\sqrt\lambda+\ell+\ell^6)\sum_i\delta_i
       +\lambda^{7/4}\big)+C_h^2x\sqrt\lambda\lesssim C_h^2 x\sqrt\lambda .
\]
Hence \eqref{transstep} follows from $C_h^2=\sqrt{K(h)}$ and $x=\ell^3\lambda$.

\textit{Step 3.} Each pulse satisfies $\int\|Z_i\|_4^4\,ds\le\sup_s\|Z_i\|_4^3\int\|Z_i\|_4\,ds\lesssim \delta_i^{-2}$.
Since the pulses are disjoint, the energy bounds and $\|w\|_4^2\le\|w\|_3\|w\|_6$ imply, after rescaling,
\[
 \|v\|_{C_tL^2}^2+\|\nabla v\|_{L^2_{t,x}}^2+\|v\|_{L^4_{t,x}}^4
 \lesssim \ell m^3(\lambda+\lambda^{-9/4})\lesssim \lambda^{13/8}.
\]
Thus $\|v\|_{L^4_{t,x}}\lesssim \lambda^{13/32}\le \lambda^{3/8}$. For each pulse, $\|g_i\|_{L^2_{t,S}}\lesssim \ell$ after zero extension.
Also $\|G-\mathbf d\|_{L^2_tH^{1/2}\cap H^{1/4}_tL^2}\le K(h)x$. By interpolation at scales $\ell,(\ell\delta_i)^2$,
\[
 \sum_i\big(\|g_i\|_{L^2_tH^{1/2}}+\|g_i\|_{H^{1/4}_tL^2}\big)
 \lesssim m^3\ell^{1/2}(1+\lambda^{-9/16})\lesssim \lambda^{21/16}.
\]
\end{proof}

\begin{remark}
As $\ell\to0$, uniformly in $z$,
$\|\nabla_S g_i\|_{L^2_{t,S}}^2=|\gamma(z)|^2\int|\nabla_\theta p_j|^2\,d\theta\,d\sigma+o(1)$.
Since $|\gamma|\ge1$ and each integral is positive, infinitely many disjoint
pulses preclude an $L^2_tH^1(S)$ trace even if the terms $G-\mathbf d$ are
summable in that space.
\end{remark}

\subsection{A tangential pulse in the dilated domain}\label{sec:burst}
By Lemma~\ref{flatcolumns} both quadratic moments vanish in the half-space. To match the pressure term through the interaction of the wave with its quadratic response, set
\[
 a=\lambda^3,\qquad \ell^4a^3=x,\qquad \ell/a=a/\sqrt\ell=\lambda,\qquad T_*=\ell^{-1/2}.
\]

Take components along $N(z)$ and $T_zS$. In flat coordinates integrate $U_j$ from
$-\infty$ along $\beta_j=(O_je_1,0)$. The factor $|\xi\cdot O_je_1|^{2m_0}$ in the proof of Lemma~\ref{flatcolumns} implies that
$U_j$ and its derivatives through order four integrate to zero on each such line. Thus $\partial_{\beta_j}^{-1}U_j$ has compactly
supported trace. Choose the sign so that $\pm(\theta,\zeta)\cdot\beta_j\ge0$. Then for $t\ge0$,
$|(\theta,\zeta)\pm t\beta_j|\ge(|(\theta,\zeta)|+t)/\sqrt2$. Integration along this ray bounds
the primitive through order four for $s\ge0$ by
\[
 C\int_0^\infty(1+|(\theta,\zeta)|+s+t)^{-40}\,dt\le C(1+|(\theta,\zeta)|+s)^{-39}.
\]
For all $z,\ell$ use the same smooth cutoffs of $|(\theta,\zeta)|/T_*$ and $s/T_*$,
equal to one up to $1/4$ and zero from $1/2$ on. Write $\chi$ for their product and take
\[
 \Div[\chi(\partial_{\beta_j}^{-1}U_j\otimes\beta_j-\beta_j\otimes\partial_{\beta_j}^{-1}U_j)],\qquad\chi p .
\]
The primitive is solenoidal, so only $\chi U_j$ and terms with $\nabla\chi$ remain. For small $\ell$,
$\chi=1$ near the support of its trace. In $X=\Phi_\ell(\theta,\zeta)=X_\ell(\theta)+\zeta N(s_z(\ell\theta))$
take the Piola image $W$ and $p_W=(\chi p)\circ\Phi_\ell^{-1}$, extended by zero since $\ell T_*=\sqrt\ell$.
The first Piola column $e(s_z(\ell\theta))/j_\ell$ reproduces the trace. Since $D\Phi_\ell(0)=I$, we have uniformly
\[
 D\Phi_\ell=I+O(\ell|X|),\qquad D^k\Phi_\ell=O(\ell^{k-1})\quad(2\le k\le5).
\]
Cutoff derivatives of order $k\ge1$ cost $O(T_*^{-k})$ with another $T_*^{-1}$ by decay
where $|(\theta,\zeta)|+s\ge T_*/4$. Since $T_*^{-2}=\ell$, the chain rule bounds geometry and
cutoff errors through order two by $C\ell(1+|X|+s)^{-12}$. Integrating in $L^2_{s,X}$ and
$L^1_sL^{6/5}_X$ and using $\|\cdot\|_{V_\ell'}\lesssim \|\cdot\|_{6/5}$ by Sobolev, we obtain
\begin{equation}\label{localresidual}
 \|W_s-\Delta W+\nabla p_W\|_{L^2_{s,X}\cap L^1_sV_\ell'}\lesssim \ell .
\end{equation}
The Piola matrix and Jacobian differ from their flat values by $O(\ell|X|)$, with
$X_3-\zeta=O(\ell|X|^2)$. Thus the first two absolute moments of $|U_j|^2$ bound the error by
$C\ell$, with tails of order $T_*^{-2}$. By cancellation on each plane in Lemma~\ref{flatcolumns},
\[
 \left|\int_{D_\ell\times(0,\infty)}(1,X_3)W_3 W_{\tanp}\,dX\,ds\right|\lesssim \ell .
\]

Let $F=-\Div(W^{\otimes2})$ and $B(s)=\int_0^s S_{s-t}PF(t)\,dt$ with zero-mean pressure $p_B$.
Since $F(0)=0$, $\|B_s\|_{6/5}\lesssim \|F_s\|_{L^1L^{6/5}}\lesssim 1$, so by scaled Stokes regularity,
$\|\nabla B\|_2+\|p_B\|_2\lesssim \|F-B_s\|_{6/5}\lesssim 1$. For $s-t\ge1$ write $S_{s-t}=S_{(s-t)/2}^2$
and pair the $L^{6/5}$ stress with the adjoint gradient. For shorter lags
use the $L^2$ force. Thus
\[
 \|\nabla S_tP\|_{2\to6}\lesssim t^{-1},\quad
 \|B(s)\|_2\lesssim \int_0^{s-1}\frac{(1+t)^{-3}}{s-t}\,dt+(1+s)^{-2}\lesssim s^{-1},\quad s\ge2 .
\]
For $s\le2$ the $L^1L^2$ force bounds $\|B(s)\|_2$. Testing by $|X|^2B$ yields
\[
 \frac d{ds}\||X|B\|_2\le2\|\nabla B\|_2+2\|p_B\|_2+\||X|F\|_2\lesssim 1 .
\]
Thus $\|(|X|+s)B(s)\|_2\lesssim s$, with $L^2(0,T_*)$ norm at most
$CT_*^{3/2}=C/a$. Cauchy--Schwarz implies
$\int (|X|+s)|B(s)|^2\,dX\lesssim s/(1+s)$, so both first moments up to $T_*$ are $O(T_*)$. Testing by $B$ shows
$\int_0^\infty\|\nabla B\|_2^2\,ds\lesssim \|W^{\otimes2}\|_{L^2_{s,X}}^2\lesssim 1$.

Along any sequence $\ell\to0$ with varying centers, align frames and extend by zero.
Uniform charts and decay imply $(1+|X_3|)W\to(1+|X_3|)U_j$ in $L^2_{s,X}$. Weak
$L^2_sH^1_X$ limits of $B$ vanish below the plane and have zero trace. Interior
solenoidal tests recover the Stokes equation with force $-\Div(U_j^{\otimes2})$. On finite intervals
the time derivative is square integrable in the dual of solenoidal $H^1_0(\R^3_+)$,
ensuring continuity in $L^2$. All pulses vanish on a common initial interval, so
Section~\ref{shared} identifies the limit as $V_j$. Thus uniformly in $z$,
\[
 \int_{D_\ell\times(0,\infty)} (1,X_3)(W_3B_{\tanp}+B_3W_{\tanp})\,dX\,ds\longrightarrow(H_j,Q_j).
\]

Let $W_i,B_i$ be the wave and full response of pulse $i$. Set $\alpha_i=ac_i$, $|c_i|\le1$,
$\tau_i=1$, $W_*=\sum_i c_i W_i$ and $n_*=4m^3\lesssim \lambda^{-1/8}$. By \eqref{localresidual} the residual on each
of the disjoint windows $0\le s_i\le T_*$ is $O(a\ell+a^2)$ in $L^2_{s,X}$.
Rescaling by $\ell^{-3}\ell^{5/2}=\ell^{-1/2}$ and applying stability, we obtain
\[
 \|v-(a/\ell)W_*\|_\E\lesssim x+n_*\ell^{-1/2}(a\ell+a^2)
 \lesssim n_*\lambda^4,\qquad
 \|v\|_\E\lesssim n_*a/\sqrt\ell\lesssim \lambda^{3/4}.
\]
In the norms of Theorem~\ref{tangent}, $\|g_i\|_{C_tH^{1/2}}+\|g_i\|_{L^2_tH^{3/2}}+\|g_i\|_{H^{3/4}_tL^2}\lesssim a/\sqrt\ell$.

Apply \eqref{commoninverse} before truncation to $\widetilde r=\ell v-aW_*-a^2\sum_i c_i^2B_i$ of zero trace.
Disjointness implies $W_*^{\otimes2}=\sum_i c_i^2W_i^{\otimes2}$. Stability and scaling bound $\ell v,aW_*$
by $Ca$ in $L^\infty_sL_X^3$ since $n_*\lambda^4\lesssim a$. By H\"older and $\|B_i\|_{L^2_{s,X}}\lesssim 1$,
\[
 \|(\ell v)^{\otimes2}-a^2W_*^{\otimes2}\|_{L^2 L^{6/5}}
 \le Ca\|\ell v-aW_*\|_{L^2_{s,X}}
 \le Ca\big(\|\widetilde r\|_{L^2_{s,X}}+n_*a^2\big).
\]
Since $\int_0^{h/\ell^2}\|B(s)\|_2\,ds\lesssim \int_0^{h/\ell^2}(1+s)^{-1}\,ds\lesssim \log(1+\ell^{-2})$,
the drift stress per pulse has $L^1L^2$ norm at most $C\ell(a+a^2\log(1+\ell^{-2}))$.
By Poincar\'e, $\|\widetilde r(0)\|_{V_\ell'}\lesssim \ell^{-3/2}x$. Using \eqref{localresidual} and absorbing $Ca\|\widetilde r\|_{L^2_{s,X}}$
we obtain $\|\widetilde r\|_{L^2_{s,X}}\lesssim \ell^{-3/2}x+n_*(a\ell+a^3)$. Truncating the responses produces
\[
 \ell v=aW_*+a^2\sum_i c_i^2 B_i\,\mathbf{1}_{0\le s_i\le T_*}+r .
\]
The truncated sum may be discontinuous in time. Integrating $\|B_i(s_i)\|_2^2\lesssim s_i^{-2}$ beyond $T_*$ yields
$\|r-\widetilde r\|_{L^2_{s,X}}\lesssim n_*a^2/\sqrt{T_*}$.
Since $a/\sqrt{T_*}=\ell$ and $a^2\le\ell$, $\|r\|_{L^2_{s,X}}\lesssim n_*a\ell$.

\subsection{Tangential correction}
At each node $(t_*,z)$ write $c_j=c_{(t_*,z,j)}$ and, in the local frame,
$\mathbf b(t_*,z)=(\ell^3a^3\mathbf H,\ell^4a^3\nabla_S\pi)(t_*,z)$.

\begin{proof}[Proof of Proposition~\ref{trans} for tangential control]
\textit{Step 1.} Extend $N$ constantly along normals. Tangential derivatives of $\mathbf H$
determine the mixed derivatives. At the wall, $\partial_N\Div\phi=0$ and the adjoint equation imply
$N\cdot\partial_{NN}\phi=-\Div_S\mathbf H$ and $(\partial_{NN}\phi)_{\tanp}=\nabla_S\pi-(\Div N)\mathbf H$.
Expanding at $(t_*,z)$ with $s=s_i$ yields
\[
 D\phi(t_i+\ell^2s,z+\ell X)=(\mathbf H+\ell X_3\nabla_S\pi)\otimes N+
 O((1+|X|^2+s)(\ell\|\mathbf H\|_{C^1}+C_h\ell^2)).
\]
On $\supp W_i$ the shifts $O(\sqrt\ell)$ along the wall and $O(\ell)$ in time are $o(h/m)$,
remaining in the rectangle. The delay contributes $O(\ell\|\mathbf H\|_{C^1})$. By Section~\ref{sec:burst} the four mixed terms in $W_i$ and $B_i$ sum to
$\mathbf b\cdot\mathbf M(c_j^3)_j+o(1)|\mathbf b|$ uniformly over all nodes, $|c_j|\le1$ and unit data.
The $W_i^{\otimes2}$ contribution is $\lesssim\ell(\ell^3a^2|\mathbf H|+\ell^4a^2|\nabla_S\pi|)\lesssim (\ell/a)|\mathbf b|=\lambda|\mathbf b|$.

\textit{Step 2.} Decay bounds Taylor errors involving $W_i$ by
$Cn_*\ell^4(a^2+a^3)(\|\mathbf H\|_{C^1}+C_h\ell)$. In local coordinates for pulse $i$ with $0\le s\le T_*$,
by \eqref{smooth} over distance $\ell|X|$ and time $\ell^2s$ from $(t_i,z)$, $|D\phi|\lesssim (1+|X|+s)(\|\mathbf H\|_{C^1}+C_h\ell)$ even outside the rectangle.
Also,
$\|(1+|X|+s)a^4B_i^{\otimes2}\|_{L^1_{s,X}}\lesssim a^4T_*=a^2\ell$ and
$\|(1+|X|+s)(aW_i+a^2B_i)\|_{L^2_{s,X}}\lesssim a+a^2T_*^{3/2}=2a$.
On the final quarter $r=\ell v$. Since $dx\,dt=\ell^5\,dX\,ds$, \eqref{terminalstress} for $r/\ell$ bounds
its square contribution by $C_h\ell^3\|r\|_{L^2_{s,X}}^2\lesssim C_h n_*^2a^2\ell^5$.

\textit{Step 3.} By Cauchy--Schwarz and Step 2, the terms linear in $r$ are bounded by
$C\ell^3(n_*a\ell)(n_*a)(\|\mathbf H\|_{C^1}+C_h\ell)$.
In \eqref{meshbounds} use $\ell^3a^3\max|\mathbf H(t_*,z)|\le\sum_{t_*,z}|\mathbf b|$.
Since $\ell^4a^3=x$ and $n_*^2\ell/a\lesssim \lambda^{3/4}$, the errors are bounded by
\[
 n_*^2\ell^4a^2(\|\mathbf H\|_{C^1}+C_h\ell)
 \lesssim \sqrt\lambda\left(\frac m h\sum_{t_*,z}|\mathbf b|+C_h x\right).
\]
Since $K(h)\lambda^{1/8}\le1$, $h^{-1}\le C_h\le\lambda^{-1/32}$. Thus
$\sqrt\lambda\,m/h=O(\lambda^{41/96})$ and $C_hm^{-3}=O(\lambda^{3/32})$ uniformly.
At each node,
$\varpi|\mathbf d\cdot\mathbf H+\mathbf q\cdot\nabla_S\pi|
\lesssim C_hm^{-3}x(|\mathbf H|+|\nabla_S\pi|)
\lesssim C_hm^{-3}|\mathbf b|=o(1)|\mathbf b|$.
Adding trace and quadrature errors and rescaling $\xi$, we obtain
\begin{equation}\label{nodestress}
 \langle\xi,v(h)\rangle\le
 \sum_{t_*,z}\big[\mathbf b\cdot\mathbf M(c_j^3)_j+o(1)|\mathbf b|\big]+K(h)x\sqrt\lambda\,\|\xi\|_{V'} .
\end{equation}

\textit{Step 4.} Take $\xi$ to be the Riesz image of $v(h)$, so each $\mathbf b$ depends on all amplitudes.
On the product of closed unit balls in $\R^4$ define the map at each node by
\[
 (c_j^3)_j\longmapsto\operatorname{proj}\big((c_j^3)_j-\mathbf M^\top\mathbf b(t_*,z)\big).
\]
Here $\operatorname{proj}$ denotes orthogonal projection onto the ball.
Stability and continuity of real cube roots make the map continuous.
At a Brouwer fixed point the projection inequality implies $(\mathbf M^\top\mathbf b)\cdot(y-(c_j^3)_j)\ge0$ for $|y|\le1$, hence
\[
 \mathbf b\cdot\mathbf M(c_j^3)_j=\min_{|y|\le1} \mathbf b\cdot\mathbf My=-|\mathbf M^\top \mathbf b| .
\]
Since $|\mathbf M^\top\mathbf b|\ge c|\mathbf b|$, \eqref{nodestress} implies
$\|v(h)\|_V^2=\langle\xi,v(h)\rangle\le K(h)x\sqrt\lambda\,\|v(h)\|_V$.
\end{proof}

\section*{Acknowledgments}
The authors used OpenAI's ChatGPT and Codex for literature search, proof exploration,
and manuscript editing, verified all arguments, and take full responsibility for all content.
A Lean~4 formalization of the main results is available at
\url{https://github.com/liuzhaobo-site/scalar-ns-lean}.

\phantomsection

\end{document}